\documentclass[11pt,twoside]{article}
\usepackage[a4paper,left=2cm,right=2cm,top=2.5cm,bottom=2cm]{geometry}
\usepackage{amsfonts}
\usepackage{authblk}
\usepackage{enumerate}
\usepackage{soul}
\usepackage{amssymb}
\usepackage[title]{appendix}
\usepackage{amsmath}
\usepackage{epsfig}
\usepackage{bbm}
\usepackage{mathrsfs}
\usepackage{latexsym,bm}
\usepackage{amsthm}
\usepackage{amscd}
\usepackage{amsbsy}
\allowdisplaybreaks
\usepackage{fancyhdr,graphicx}
\usepackage{indentfirst}
\usepackage{chngcntr}
\numberwithin{equation}{section}
\usepackage{booktabs,longtable,array}
\usepackage{cite}
\usepackage{pdfpages}
\usepackage{multirow}
\usepackage{mathtools}
\usepackage{microtype}
\usepackage{enumitem}
\usepackage{caption}
\usepackage{subcaption}
\usepackage{aliascnt}
\usepackage{xcolor}
\usepackage{url}
\usepackage{listings}
\usepackage{hyperref}
\usepackage[capitalise,nameinlink,noabbrev]{cleveref}
\crefname{theorem}{Theorem}{Theorems}
\crefname{lemma}{Lemma}{Lemmas}
\crefname{proposition}{Proposition}{Propositions}
\crefname{corollary}{Corollary}{Corollaries}
\crefname{definition}{Definition}{Definitions}
\crefname{remark}{Remark}{Remarks}
\crefname{claim}{Claim}{Claims}
\crefname{example}{Example}{Examples}
\crefname{conjecture}{Conjecture}{Conjectures}

\crefname{section}{Section}{Sections}
\crefname{subsection}{Subsection}{Subsections}
\crefname{appendix}{Appendix}{Appendices}

\crefname{figure}{Figure}{Figures}
\crefname{table}{Table}{Tables}
\hypersetup{
	colorlinks=true,
	linkcolor=blue,
	anchorcolor=blue,
	citecolor=blue,
	urlcolor=blue}
\graphicspath{{figures/}}
\setlist{nosep,leftmargin=*}

\title{A new construction for square estimate of the number of hyperbolic limit cycles in a single nest of planar polynomial vector fields}
\author[]{Xiuli Cen}
\author[]{Shangming Chen}
\author[]{Chunhang Zhang\thanks{Corresponding author.}}
\affil[]{School of Mathematics and Statistics, HNP-LAMA, Central South University, Changsha, Hunan 410083, China}

\date{}

\let\oldabstract\abstract
\let\endoldabstract\endabstract
\renewenvironment{abstract}{\oldabstract\small}{\endoldabstract}

\newtheorem{theorem}{Theorem}[section]
\crefname{theorem}{theorem}{theorems}
\Crefname{theorem}{Theorem}{Theorems}

\newaliascnt{proposition}{theorem}
\newtheorem{proposition}[proposition]{Proposition}
\aliascntresetthe{proposition}
\crefname{proposition}{proposition}{propositions}
\Crefname{proposition}{Proposition}{Propositions}

\newaliascnt{assumption}{theorem}
\newtheorem{assumption}[assumption]{Assumption}
\aliascntresetthe{assumption}
\crefname{assumption}{assumption}{assumptions}
\Crefname{assumption}{Assumption}{Assumptions}

\newaliascnt{corollary}{theorem}
\newtheorem{corollary}[corollary]{Corollary}
\aliascntresetthe{corollary}
\crefname{corollary}{corollary}{corollaries}
\Crefname{corollary}{Corollary}{Corollaries}

\newaliascnt{lemma}{theorem}
\newtheorem{lemma}[lemma]{Lemma}
\aliascntresetthe{lemma}
\crefname{lemma}{lemma}{lemmas}
\Crefname{lemma}{Lemma}{Lemmas}

\newaliascnt{claim}{theorem}

\aliascntresetthe{claim}
\crefname{claim}{claim}{claims}
\Crefname{claim}{Claim}{Claims}

\newaliascnt{example}{theorem}

\aliascntresetthe{example}
\crefname{example}{example}{examples}
\Crefname{example}{Example}{Examples}

\newaliascnt{conjecture}{theorem}

\aliascntresetthe{conjecture}
\crefname{conjecture}{conjecture}{conjectures}
\Crefname{conjecture}{Conjecture}{Conjectures}

\newaliascnt{definition}{theorem}

\aliascntresetthe{definition}
\crefname{definition}{definition}{definitions}
\Crefname{definition}{Definition}{Definitions}

\theoremstyle{remark}
\newaliascnt{remark}{theorem}
\newtheorem{remark}[remark]{Remark}
\aliascntresetthe{remark}
\crefname{remark}{remark}{remarks}
\Crefname{remark}{Remark}{Remarks}

\newcommand{\R}{\mathbb R}

\newcommand{\eps}{\varepsilon}
\newcommand{\Th}{\Theta}
\newcommand{\calX}{\mathcal X}
\newcommand{\calT}{\mathcal T}
\newcommand{\dd}{\,\mathrm{d}}

\begin{document}
	\maketitle
	\begin{abstract}
        For every integer $n\geq3$, we construct a planar polynomial vector field of degree $n$ with at least $4[(n-1)/2]^2$ hyperbolic limit cycles. The origin is its unique finite singular point, and these limit cycles form a single nest around the origin.
		The construction is based on a perturbation of a global center in polar coordinates. By combining circular tangencies with transverse curve intersections, we balance the asymptotic behaviors of the first-order radial displacement function to obtain two simple zeros near each of the $2k^2$ distinguished radii.
	\end{abstract}
	
	\noindent\textbf{2020 Math Subject Classification: } Primary 34C07; Secondary 34C23, 37C27.
	
	\renewcommand{\thefootnote}{}
	\footnotetext{E-mail addresses: cenxiuli2010@163.com (X. Cen), cenxiuli@csu.edu.cn (X. Cen),
    shangmingchen\_edu@163.com (S. Chen),
    chunhangzhang2025@163.com (C. Zhang).}
	\renewcommand{\thefootnote}{\arabic{footnote}}
	
	\section{Introduction}\label{sec:introduction}
	
	The second part of Hilbert's sixteenth problem concerns the maximum number and relative configurations of limit cycles of planar polynomial vector fields. Let $H(n)$ denote the maximum number of limit cycles among planar polynomial vector fields of degree $n$. The problem asks whether $H(n)$ is finite for each $n$ and, if so, what its exact value is. The exact value of $H(2)$ remains open. 
Kaloshin \cite{Kaloshin2003Invent} studied
the existential Hilbert sixteenth problem
and obtained an explicit upper bound for
the cyclicity of elementary polycycles
in generic parameter families.
Gavrilov \cite{Gavrilov2001Invent} studied
the infinitesimal Hilbert sixteenth problem
in the quadratic case and proved that
quadratic vector fields sufficiently close
to certain Hamiltonian vector fields
have at most two limit cycles.
Binyamini, Novikov and Yakovenko
\cite{BinyaminiNovikovYakovenko2010}
gave a constructive solution to the
infinitesimal Hilbert sixteenth problem
by establishing an explicit double-exponential
upper bound for the number of isolated
zeros of Abelian integrals. For further results on this problem,
see \cite{Gasull2021,GasullSantana2025}
and the references therein.

	Considerable effort has been devoted to obtaining lower bounds for $H(n)$. 
Ilyashenko \cite{Ilyashenko1969} obtained
$H(n)\ge(n^2+n-2)/2$ by studying limit-cycle
bifurcations from closed level curves of
polynomial Hamiltonian systems.
 Christopher and Lloyd \cite{ChristopherLloyd1995} obtained a lower bound of order $n^2\log n$. Li, Chan and Chung \cite{LiChanChung2002}
obtained new lower bounds for $H(n)$ and
configurations of limit cycles by perturbing
$\mathbb{Z}_2$- or $\mathbb{Z}_4$-equivariant
Hamiltonian systems.
Han and Li \cite{HanLi2012} further showed that
$H(n)$ grows at least as rapidly as
$\frac{1}{2\ln 2}(n+2)^2\ln(n+2)$
for sufficiently large $n$. 
Prohens and Torregrosa \cite{ProhensTorregrosa2019}
established new lower bounds for $H(n)$
for $4\le n\le10$ by using simultaneous
degenerate Hopf bifurcations of symmetric
Darboux reversible centers. The resulting
limit cycles form three nests.
More recently, Shi and Wang \cite{ShiWang2027}
obtained $H(n)\ge(n^2+3)/4$ for odd $n\ge3$
by studying limit-cycle bifurcations near
homoclinic and heteroclinic loops of a
polynomial Hamiltonian system.
These constructions allow limit cycles to occur
in different nests. The study of lower bounds for the number of limit cycles is closely related to that of critical periods in planar polynomial systems, as discussed in \cite{ChristopherLiTorregrosa2024}. Several studies have established lower bounds for the number of critical periods; see \cite{CimaGasullDaSilva2008,GasullLiuYang2010,Cen2021}. In 2024, De Maesschalck and Torregrosa \cite{DeMaesschalckTorregrosa2024} constructed planar polynomial systems of odd degree $n$ having at least $n^2-2$ critical periods in a single period annulus. Another problem is to determine how many limit cycles can coexist in a single nest surrounding one singular point.
	
	One way to obtain nested limit cycles around a single singular point is to study local bifurcations near centers and weak foci. In 1954, Otrokov \cite{Otrokov1954} obtained a lower bound of order $n^2/2$ for the number of limit cycles near a single singular point. Let $M(n)$ denote the maximum number of small-amplitude limit cycles bifurcating from an elementary center or focus of a polynomial vector field of degree $n$. 
	Liang and Torregrosa \cite{LiangTorregrosa2015}
	proved that $M(n)\ge n^2+n-2$ for $4\le n\le13$.
	Subsequently, Gouveia and Torregrosa
	\cite{GouveiaTorregrosa2021} established
	$M(5)\ge33$, $M(7)\ge61$, $M(8)\ge76$,
	and $M(9)\ge88$.
	Giné et al. \cite{GineGouveiaTorregrosa2021}
	obtained $M(3)\ge12$ and $M(4)\ge21$.
	They also conjectured that $M(n)=n^2+3n-6$
	for $n\ge3$.
	Bastos et al. \cite{BastosBuzziTorregrosa2021}
	obtained $M(6)\ge48$.

	Limit cycles nested around a single singular point can also be obtained by perturbing the period annulus of a center. In 2001, Li et al. \cite{LiLiLlibreZhang2001} constructed polynomial systems of odd degree $n$ with at least $(n+1)(n+3)/8-1$ limit cycles bifurcating from a period annulus. Movasati \cite{Movasati2004} established a lower bound of $n^2-2$ for the cyclicity of a vanishing cycle around a center in a class of logarithmic polynomial systems.
	In 2009, Li et al. \cite{LiLlibreYangZhang2009}
	studied limit cycles bifurcating from the period
	annuli of quasi-homogeneous centers and obtained
	a lower bound of order $3n^2/16$ for arbitrarily
	large odd $n$.
	More recently, De Maesschalck and Torregrosa
	\cite{DeMaesschalckTorregrosa2025} constructed polynomial
	systems of odd degree $n$ with at least $(n-1)^2/2$
	limit cycles forming a single nest around their unique
	finite singular point.
	
	The construction of De Maesschalck and Torregrosa
	\cite{DeMaesschalckTorregrosa2025} is based on
	non-hyperbolic slow-fast analysis and counting
	sign changes of a Melnikov function. However, their proof does not establish the hyperbolicity of the resulting limit cycles.

We improve this lower bound by introducing nondegenerate tangencies between an algebraic curve and circles centered at the origin. Let $F(x,y)$ and $G(x,y)$ be two real polynomials of degree $k$ such that the curve $F(x,y)=0$ has $k^2$ nondegenerate circular tangencies, the curves $F(x,y)=0$ and $G(x,y)=0$ have $k^2$ transverse intersections, and the $2k^2$ points have pairwise distinct radial coordinates. Under the geometric conditions stated in Assumption~\ref{ass:geometry}, both configurations contribute negatively to the first-order radial displacement function, although their asymptotic orders differ. By suitably choosing the parameters, we obtain at least two simple zeros near each of the $2k^2$ distinguished radii, yielding at least $4k^2$ hyperbolic limit cycles in a single nest surrounding the unique finite singular point. In Section~\ref{sec:construction}, we show that these geometric conditions can be realized for every integer $k\ge1$.

	A collection of limit cycles is said to form a single
nest if they are nested one inside another.
Let $H_{\rm nest}(n)$ denote the maximum number of
 limit cycles in a single nest
among planar polynomial vector fields of degree $n$.

For real polynomials $F(x,y)$ and $G(x,y)$ and parameters
$\alpha>0$, $\beta>0$, and $\gamma\in\R$, set

\begin{equation*}
\Theta F=-yF_x+xF_y,\qquad
\Theta^2F=y^2F_{xx}-2xyF_{xy}+x^2F_{yy}-xF_x-yF_y,
\end{equation*}
and
\[
\Omega_\alpha=F^2+\alpha G^2+\alpha^2,
\qquad
\Phi_\alpha=-F\Theta^2F
+\alpha^{3/4}(G^2-\beta)+\gamma\Omega_\alpha.
\]

Our main result is the following.

\begin{theorem}\label{thm:main}
Let $k\ge1$ be an integer and let $F$ and $G$
be real polynomials of degree $k$ satisfying
Assumption~\ref{ass:geometry} in
Section~\ref{sec:preliminaries}.
Then there exist constants $\beta>0$,
$0<\alpha<1$, $\gamma\in\R$, and $\eps_0>0$
such that, for every $0<|\eps|<\eps_0$,
the polynomial system
\begin{equation}\label{eq:constructive-main-system}
\begin{aligned}
\dot x&=-y\Omega_\alpha+\eps x\Phi_\alpha,\\
\dot y&=x\Omega_\alpha+\eps y\Phi_\alpha
\end{aligned}
\end{equation}
has degree exactly $2k+1$ and at least $4k^2$
distinct hyperbolic limit cycles.
The origin is its unique finite singular point,
and these limit cycles form a single nest
around the origin.
\end{theorem}

	In Section~\ref{sec:construction}, we construct
polynomials $F$ and $G$ satisfying
Assumption~\ref{ass:geometry} for every
integer $k\ge1$. As a consequence of
Theorem~\ref{thm:main}, we obtain the following estimate.
	
	\begin{corollary}\label{cor:bound}
		For $n\ge3$,
		\[
		H_{\rm nest}(n)
		\ge
		4\left[\frac{n-1}{2}\right]^2
		=
		\begin{cases}
			(n-1)^2, & n\text{ odd},\\
			(n-2)^2, & n\text{ even}.
		\end{cases}
		\]
	\end{corollary}

	For odd degrees $n$, the construction of De Maesschalck and Torregrosa
	\cite{DeMaesschalckTorregrosa2025} gives the lower bound
	\[
	\frac{(n-1)^2}{2}.
	\]
	Thus the present construction doubles this lower bound for odd degrees.
	
	The reason for this improvement can be seen directly from the geometry
	of the construction. In \cite{DeMaesschalckTorregrosa2025}, the lower bound for limit cycles is obtained by exploiting transverse intersections of  two algebraic curves. In the present paper the
	nondegenerate tangencies of $F=0$ with circles centered at the origin
	provide a further $k^2$ distinguished radii. This gives $2k^2$
	distinguished radii instead of $k^2$, and  at least two zeros of the first-order radial displacement function are
	obtained near each of them. However, the hyperbolicity of the
	constructed limit cycles in \cite{DeMaesschalckTorregrosa2025} was not established. In our construction, the
	relevant zeros of the first-order displacement function are simple, and the
	corresponding limit cycles are hyperbolic.

	The paper is organized as follows.
Section~\ref{sec:preliminaries} introduces the geometric
assumptions (see Assumption~\ref{ass:geometry} below)
and collects the comparison estimates used later.
Section~\ref{sec:proof} completes the proof of
Theorem~\ref{thm:main}.
Section~\ref{sec:construction} provides a construction
of polynomials $F$ and $G$ satisfying
Assumption~\ref{ass:geometry} and presents
a corresponding quintic system.
Section~\ref{sec:discussion} discusses the relation
with previous constructions and further questions.
Appendix~\ref{app:geometry-proof} contains the proof
of Proposition~\ref{prop:realization}.

	\section{Geometric assumptions and preliminary estimates}\label{sec:preliminaries}
	
	This section introduces the geometric assumptions on $F$ and $G$ and collects the analytic estimates needed
	for the proof of Theorem~\ref{thm:main}.

	\subsection{Circular tangencies and intersections}
	
	Let
	$\rho(x,y)=x^2+y^2$.
	For polynomials $F(x,y)$ and $G(x,y)$, write
	\[
	f(r,\theta)=F(r\cos\theta,r\sin\theta),\qquad
	g(r,\theta)=G(r\cos\theta,r\sin\theta).
	\]
	Then
	\[
	f_\theta(r,\theta)=\Th F(r\cos\theta,r\sin\theta),
	\qquad
	f_{\theta\theta}(r,\theta)=\Th^2F(r\cos\theta,r\sin\theta).
	\]
	Define
	\[
	\calT(F)=\{p\in\R^2:F(p)=\Th F(p)=0\},
	\]
	and
	\[
	\calX(F,G)=\{p\in\R^2:F(p)=G(p)=0\}.
	\]
	
	Recall that a point $p\in\{F=0\}$ is regular if $\nabla F(p)\ne0$.
	Since $(-y,x)$ is tangent to the circle centered at the origin through
	$p=(x,y)$ and
	\[
	\Th F=\nabla F\cdot(-y,x),
	\]
	a regular point $p\ne0$ belongs to $\calT(F)$ precisely when $F=0$
	is tangent at $p$ to the circle centered at the origin through $p$.
	
	Let
	\[
	p=(r\cos\theta,r\sin\theta)\in\calT(F)
	\]
	be a nonzero regular point of $F=0$, with $r=|p|$.
	Then $r>0$ and $f_\theta(r,\theta)=0$. Since the polar coordinate
	vectors $\partial_r$ and $\partial_\theta$ are linearly independent for
	$r>0$, the equalities
	$f_r(r,\theta)=f_\theta(r,\theta)=0$
	would imply $\nabla F(p)=0$. Hence regularity gives
	$f_r(r,\theta)\ne0$, and
	\begin{equation}\label{eq:tangency-jacobian}
		\det\frac{\partial(F,-\Th F)}{\partial(r,\theta)}(p)
		=-f_r(r,\theta)f_{\theta\theta}(r,\theta).
	\end{equation}
	We call such a circular tangency nondegenerate if
	$f_{\theta\theta}(r,\theta)\ne0.$
	This is further
	equivalent to the curves $F=0$ and $-\Th F=0$ meeting transversely at
	$p$ by \eqref{eq:tangency-jacobian}.
	
	We use the following geometric assumptions on the polynomials $F$ and $G$.
	Their realization for every $k\ge1$ is given in Section~\ref{sec:construction}.

	\begin{assumption}\label{ass:geometry}
		Let $k\ge1$ be an integer. The real polynomials $F$ and $G$ have degree $k$ and satisfy:
		\begin{enumerate}[label=\textup{(G\arabic*)},ref=\textup{(G\arabic*)}]
			\item\label{G1}
			$F=0$ is a nonsingular real affine curve and $F(0,0)\ne0$,
			
			\item\label{G2}
			$\calT(F)$ consists of exactly $k^2$ real points, and at every
			$p=(r\cos\theta,r\sin\theta)\in\calT(F)$,
			\[
			f_{\theta\theta}(r,\theta)\ne0,
			\]
			
			\item\label{G3}
			$\calX(F,G)$ consists of exactly $k^2$ real transverse intersections,
			
			\item\label{G4}
			the sets $\calT(F)$ and $\calX(F,G)$ are disjoint, and the values
			$\rho(p)$ on  $\calT(F)\cup \calX(F,G)$ are pairwise distinct.
		\end{enumerate}
		Consequently, $G(p)\ne0$ on $\calT(F)$ and $\Th F(p)\ne0$ on $\calX(F,G)$.
	\end{assumption}
	
	A radius $r_0>0$ is called \emph{special} if the circle
	$
	x^2+y^2=r_0^2
	$
	contains a point of
	$
	\calT(F)\cup\calX(F,G),
	$
	and is called \emph{ordinary} otherwise.  By \ref{G2}--\ref{G4},
	there are exactly $2k^2$ special radii.  At an ordinary radius $r_0$, the circle $x^2+y^2=r_0^2$ contains
	neither a circular tangency of $\calT(F)$ nor a point of $\calX(F,G)$.  Hence, if
	\[
	f(r_0,\theta)=0,
	\]
	then
	\[
	f_\theta(r_0,\theta)\ne0,
	\qquad
	g(r_0,\theta)\ne0.
	\]
	Thus every angular zero of $f(r_0,\cdot)$ is simple.
	
	\begin{remark}\label{rem:notation-convention}
		In what follows, $r>0$ denotes the radius, while
$\rho=x^2+y^2=r^2$ denotes the squared radius.
We write
\[
p_t=(r_t\cos\theta_t,r_t\sin\theta_t)
\quad\text{and}\quad
p_x=(r_x\cos\theta_x,r_x\sin\theta_x)
\]
for a circular tangency and a transverse intersection,
respectively.

	\end{remark}
	

	\subsection{Integral estimates}
	
	The following estimates will be used repeatedly in our proofs.
	
	\begin{lemma}\label{lem:comparison-integrals}
		For fixed $\eta>0$, there exist positive constants $c_{\eta,1},c_{\eta,2},c_{\eta,3}$ and $C_{\eta,1},\ldots,C_{\eta,4}$ such that, for $0<\alpha<1$,
		\begin{align*}
			c_{\eta,1}\alpha^{-1/4}
			&\le \int_{-\eta}^{\eta}\frac{s^2}{s^4+\alpha}\dd s
			\le C_{\eta,1}\alpha^{-1/4},\\
			c_{\eta,2}\alpha^{-3/4}
			&\le \int_{-\eta}^{\eta}\frac{\dd s}{s^4+\alpha}
			\le C_{\eta,2}\alpha^{-3/4},\\
			c_{\eta,3}\alpha^{-1}
			&\le \int_{-\eta}^{\eta}\frac{\dd s}{s^2+\alpha^2}
			\le C_{\eta,3}\alpha^{-1},\\
			\int_{-\eta}^{\eta}\frac{|s|}{s^2+\alpha^2}\dd s
			&\le C_{\eta,4}(1+|\log\alpha|).
		\end{align*}
	\end{lemma}
	
	\begin{proof}
		For the first integral, the substitution $s=\alpha^{1/4}u$ gives
		\[
		\int_{-\eta}^{\eta}\frac{s^2}{s^4+\alpha}\dd s
		=\alpha^{-1/4}
		\int_{-\eta\alpha^{-1/4}}^{\eta\alpha^{-1/4}}
		\frac{u^2}{1+u^4}\dd u.
		\]
		Let $\delta=\min\{1,\eta\}$.  Since $0<\alpha<1$, the last integration
		interval contains $[-\delta,\delta]$.  The integrand is positive and
		integrable on $\R$, so
		\[
		\int_{-\delta}^{\delta}\frac{u^2}{1+u^4}\dd u
		\le
		\int_{-\eta\alpha^{-1/4}}^{\eta\alpha^{-1/4}}
		\frac{u^2}{1+u^4}\dd u
		\le
		\int_{\R}\frac{u^2}{1+u^4}\dd u.
		\]
		This proves the first two-sided estimate with positive constants independent
		of $\alpha$.  The same substitution gives
		\[
		\int_{-\eta}^{\eta}\frac{\dd s}{s^4+\alpha}
		=\alpha^{-3/4}
		\int_{-\eta\alpha^{-1/4}}^{\eta\alpha^{-1/4}}
		\frac{\dd u}{1+u^4},
		\]
		and the identical argument proves the second estimate.
		
		For the third integral, $s=\alpha u$ yields
		\[
		\int_{-\eta}^{\eta}\frac{\dd s}{s^2+\alpha^2}
		=\alpha^{-1}
		\int_{-\eta/\alpha}^{\eta/\alpha}\frac{\dd u}{1+u^2}.
		\]
		The scaled interval again contains $[-\delta,\delta]$ and is contained in
		$\R$, which proves both bounds. 
		Finally, direct integration on the two half intervals gives
		\[
		\int_{-\eta}^{\eta}\frac{|s|}{s^2+\alpha^2}\dd s
		=2\int_0^\eta\frac{s}{s^2+\alpha^2}\dd s
		=\log\left(1+\frac{\eta^2}{\alpha^2}\right).
		\]
		Since $0<\alpha<1$,
		\[
		\begin{aligned}
			\log\left(1+\frac{\eta^2}{\alpha^2}\right)
			&=\log(\eta^2+\alpha^2)-2\log\alpha\\
			&\le \log(1+\eta^2)+2|\log\alpha|\\
			&\le C_{\eta,4}(1+|\log\alpha|),
		\end{aligned}
		\]
		where one may take
		$C_{\eta,4}=\max\{2,\log(1+\eta^2)\}$.  This completes all four estimates.
	\end{proof}
	
	
	\begin{lemma}\label{lem:uniform-cancel}
		Let $\psi(u)$, $\chi(u)\in C^1[-\eta,\eta]$ satisfy
		\[
		|\psi(0)|\ge \psi_*>0,
		\qquad
		\|\psi\|_{C^1}+\|\chi\|_{C^1}\le L.
		\]
		Then there exists a constant $C>0$, depending only on
		$\psi_*$, $L$, and $\eta$, such that
		\[
		\left|
		\int_{-\eta}^{\eta}
		\frac{u\chi(u)}
		{u^2+\alpha\psi(u)^2+\alpha^2}\dd u
		\right|
		\le C,
		\qquad 0<\alpha<1.
		\]
	\end{lemma}
	
	\begin{proof}
		Set
		\[
		\delta=\min\left\{\eta,\frac{\psi_*}{2L}\right\}.
		\]
		For $|u|\le\delta$, the Mean Value Theorem gives
		\[
		|\psi(u)-\psi(0)|\le L|u|\le\frac{\psi_*}{2},
		\]
		and one has
		\[
		|\psi(u)|\ge\frac{\psi_*}{2}.
		\]
		Write
		\[
		D_\alpha(u)=u^2+\alpha\psi(u)^2+\alpha^2,
		\qquad
		D_\alpha^0(u)=u^2+\alpha\psi(0)^2+\alpha^2.
		\]
		Thus, on $[-\delta,\delta]$,
		\begin{equation}\label{Deps0}
		D_\alpha(u),\,D_\alpha^0(u)
		\ge u^2+\frac{\psi_*^2}{4}\alpha,
		\end{equation}
		while
		\begin{equation}\label{Depsdifference}
		|D_\alpha(u)-D_\alpha^0(u)|
		\le 2L^2\alpha|u|.
		\end{equation}
		
		We first consider the integral over $[-\delta,\delta]$. Since
		$D_\alpha^0(u)$ is even,
		\[
		\int_{-\delta}^{\delta}
		\frac{u\chi(0)}{D_\alpha^0(u)}\dd u=0.
		\]
		Therefore
		\begin{equation}\label{D-integer}
			\int_{-\delta}^{\delta}\frac{u\chi(u)}{D_\alpha(u)}\dd u
			=
			\int_{-\delta}^{\delta}
			\frac{u(\chi(u)-\chi(0))}{D_\alpha(u)}\dd u
			+
			\int_{-\delta}^{\delta}
			u\chi(0)
			\left(
			\frac1{D_\alpha(u)}-\frac1{D_\alpha^0(u)}
			\right)\dd u.
		\end{equation}
		By \eqref{Deps0} and $|\chi(u)-\chi(0)|\le L|u|$, the first term of \eqref{D-integer} is bounded by
		\[
		L\int_{-\delta}^{\delta}
		\frac{u^2}{u^2+\frac{\psi_*^2}{4}\alpha}\dd u
		\le 2L\delta.
		\]
		For the second term of \eqref{D-integer},
		\[
		\left|
		\frac1{D_\alpha(u)}-\frac1{D_\alpha^0(u)}
		\right|
		\le
		\frac{2L^2\alpha|u|}
		{(u^2+\frac{\psi_*^2}{4}\alpha)^2}
		\]
        from \eqref{Deps0} and \eqref{Depsdifference}.
		Hence
		\[
		\left|
		\int_{-\delta}^{\delta}
		u\chi(0)
		\left(
		\frac1{D_\alpha(u)}-\frac1{D_\alpha^0(u)}
		\right)\dd u
		\right|
		\le
		2L^3\alpha
		\int_{-\delta}^{\delta}
		\frac{u^2}{(u^2+\frac{\psi_*^2}{4}\alpha)^2}\dd u.
		\]
		With $u=\sqrt{\alpha}\,v$, the right-hand side is bounded by
		\[
		2L^3\sqrt{\alpha}
		\int_{\mathbb R}
		\frac{v^2}{(v^2+\frac{\psi_*^2}{4})^2}\dd v,
		\]
		uniformly for $0<\alpha<1$.
		
		On the complementary set $\delta\le|u|\le\eta$, one simply uses
		$D_\alpha(u)\ge u^2$ to obtain
		\[
		\left|
		\int_{\delta\le|u|\le\eta}
		\frac{u\chi(u)}{D_\alpha(u)}\dd u
		\right|
		\le
		2L\int_\delta^\eta\frac{\dd u}{u}=2L\log(\frac{\eta}{\delta}),
		\]
		which is finite and depends only on $\delta$, $L$, and $\eta$.
		Combining the two bounds proves the result.
	\end{proof}
	
	\section{Proof of the main theorem}\label{sec:proof}

	Throughout this section, $F$ and $G$ satisfy Assumption~\ref{ass:geometry}. We prove the conclusion of Theorem~\ref{thm:main} for any such pair. The existence of these polynomials is established in Proposition~\ref{prop:realization}.
	
	\subsection{Setup and return map}
	\label{sec:dynamical-setup}
	
	For
	$\alpha>0$, define
	\begin{equation*}
		\Omega_\alpha=F^2+\alpha G^2+\alpha^2.
	\end{equation*}
	For $\lambda,\gamma\in\R$ and $\beta>0$, let
	\begin{equation*}
		\mathcal R_{\alpha,\lambda,\gamma}
		=
		-F\Th^2F+\lambda(G^2-\beta)+\gamma\Omega_\alpha.
	\end{equation*}
	We consider the polynomial system
	\begin{equation}\label{eq:system}
		\begin{aligned}
			\dot x&=-y\Omega_\alpha
			+\eps x\mathcal R_{\alpha,\lambda,\gamma},\\
			\dot y&=x\Omega_\alpha
			+\eps y\mathcal R_{\alpha,\lambda,\gamma}.
		\end{aligned}
	\end{equation}
	When $\lambda=\alpha^{3/4}$,
	system \eqref{eq:system} coincides with system
	\eqref{eq:constructive-main-system}.

	In polar coordinates, system \eqref{eq:system} can be rewritten as
	\begin{equation}\label{eq:polar}
		\begin{aligned}
			\dot r
			&=\eps r\mathcal R_{\alpha,\lambda,\gamma}(r,\theta),\\
			\dot\theta
			&=\Omega_\alpha(r,\theta).
		\end{aligned}
	\end{equation}
	Since
	$
	\Omega_\alpha(r,\theta)\ge\alpha^2>0,
	$
	the angular variable is strictly increasing.  Hence $\theta$ may be used
	as the independent variable for $r>0$.  We study the first-order radial displacement function
	associated with the Poincar\'e return map;
	see \cite{Han2017,Roussarie1998}.
	
	\begin{lemma}
		\label{lem:degree-sing}
		The system \eqref{eq:system} has degree exactly $2k+1$.
		For $\alpha>0$, the origin is its unique finite singular point.
	\end{lemma}
	
	\begin{proof}
		Since $F$ and $G$ both have degree exactly $k$,
we have $\deg\Omega_\alpha=2k$.
As $\Theta$ does not increase the total degree,
both components of system~\eqref{eq:system}
have degree at most $2k+1$. Let $F_k$ and $G_k$ denote the homogeneous parts of degree $k$ of $F$ and $G$, respectively. Let $P_{2k+1}$ and $Q_{2k+1}$ denote the homogeneous parts of degree
		$2k+1$ of the two components of system \eqref{eq:system}. If
		$(\mathcal R_{\alpha,\lambda,\gamma})_{2k}$ denotes the homogeneous part
		of $\mathcal R_{\alpha,\lambda,\gamma}$ of degree $2k$, then
		\[
		\begin{aligned}
			P_{2k+1}
			&=-y(F_k^2+\alpha G_k^2)
			+\eps x(\mathcal R_{\alpha,\lambda,\gamma})_{2k},\\
			Q_{2k+1}
			&=x(F_k^2+\alpha G_k^2)
			+\eps y(\mathcal R_{\alpha,\lambda,\gamma})_{2k}.
		\end{aligned}
		\]
		Therefore,
		\[
		xQ_{2k+1}-yP_{2k+1}
		=(x^2+y^2)(F_k^2+\alpha G_k^2)\not\equiv0.
		\]
		Thus these two homogeneous parts cannot both vanish, and the
		degree of the vector field is exactly $2k+1$.
		The origin is a singular point.  If a point with $r>0$ were singular, then
		\[
		0=x\dot y-y\dot x=r^2\Omega_\alpha\ge r^2\alpha^2>0,
		\]
		a contradiction.  Thus the origin is the unique finite singular point.
	\end{proof}
	
	For $r>0$, dividing the equations in system \eqref{eq:polar} gives
	\begin{equation}\label{eq:radial}
		\frac{\mathrm{d}r}{\mathrm{d}\theta}
		=\eps h_\alpha(r,\theta),
		\qquad
		h_\alpha(r,\theta)
		=r\frac{\mathcal R_{\alpha,\lambda,\gamma}(r,\theta)}
		{\Omega_\alpha(r,\theta)}.
	\end{equation}
	For each initial radius $r_0>0$, let
$r(\theta;r_0,\eps,\alpha)$ denote the solution
of equation \eqref{eq:radial} satisfying
$r(0;r_0,\eps,\alpha)=r_0$.
The Poincar\'e return map on the ray $\theta=0$
is then defined by
\[
\Pi_{\eps,\alpha}(r_0)
=r(2\pi;r_0,\eps,\alpha).
\]
	
	\begin{lemma}\label{lem:poincare}
		Fix $F,G$, $\alpha>0$, $\beta>0$, $\lambda,\gamma\in\R$, and a compact
		interval $I\subset(0,\infty)$.  Then there exist a bounded open interval
		$I_0$ satisfying
		\[
		I\subset I_0,
		\qquad
		\overline{I_0}\subset(0,\infty),
		\]
		and constants $\eps_0,C>0$ such that
		$\Pi_{\eps,\alpha}(r)$ is jointly real analytic in $(\eps,r)$ on
		\[
		(-\eps_0,\eps_0)\times I_0
		\]
		and
		\begin{equation}\label{eq:poincare-expansion}
			\left\|
			\Pi_{\eps,\alpha}(r)-r
			-\eps rM_{\alpha,\lambda,\gamma}(r)
			\right\|_{C^1(I)}
			\le C\eps^2.
		\end{equation}
		Here
		\begin{equation*}
			M_{\alpha,\lambda,\gamma}
			=K_\alpha+\lambda J_\alpha+2\pi\gamma,
		\end{equation*}
		where
		\begin{align}
			K_\alpha(r)
			&=-\int_0^{2\pi}
			\frac{f(r,\theta)f_{\theta\theta}(r,\theta)}
			{f(r,\theta)^2+\alpha g(r,\theta)^2+\alpha^2}\dd\theta,
			\label{eq:K}\\
			J_\alpha(r)
			&=\int_0^{2\pi}
			\frac{g(r,\theta)^2-\beta}
			{f(r,\theta)^2+\alpha g(r,\theta)^2+\alpha^2}\dd\theta.
			\label{eq:J}
		\end{align}
		Moreover, $M_{\alpha,\lambda,\gamma}(r)$ is real analytic in $r$ on
		$(0,\infty)$, and
		\[
		\mathscr E(\eps,r)=
		\begin{cases}
			\dfrac{\Pi_{\eps,\alpha}(r)-r}{\eps},
			&\eps\ne0,\\[1ex]
			rM_{\alpha,\lambda,\gamma}(r),
			&\eps=0,
		\end{cases}
		\]
		is $C^1$ in $(\eps,r)$ on a neighborhood of $\{0\}\times I$.
	\end{lemma}

\begin{proof}
Choose a bounded open interval $I_0$ and a compact
interval $I_*$ such that
\[
I\subset I_0,\qquad
\overline{I_0}\subset\operatorname{int}I_*
\subset(0,\infty).
\]
The inequality
\[
\Omega_\alpha(r,\theta)
=f(r,\theta)^2+\alpha g(r,\theta)^2+\alpha^2
\ge\alpha^2>0
\]
ensures that
\[
h_\alpha(r,\theta)
=r\frac{\mathcal R_{\alpha,\lambda,\gamma}(r,\theta)}
{\Omega_\alpha(r,\theta)}
\]
is real analytic in $(r,\theta)$ on a neighborhood
of $I_*\times[0,2\pi]$.

At $\eps=0$, every solution of equation \eqref{eq:radial}
with initial value $r_0\in\overline{I_0}$ is constant
and remains in $\operatorname{int}I_*$ throughout
$[0,2\pi]$.
By the continuous dependence of solutions on initial
values and parameters, there exists $\eps_0>0$
such that every solution of equation \eqref{eq:radial} with
$r(0)=r_0\in I_0$ and $|\eps|<\eps_0$
exists and remains in $\operatorname{int}I_*$
for all $\theta\in[0,2\pi]$.
The analytic dependence of solutions on initial values
and parameters then implies that the Poincar\'e
return map
\[
\Pi_{\eps,\alpha}(r_0)=r(2\pi;r_0,\eps,\alpha)
\]
is jointly real analytic in $(\eps,r_0)$ on
$(-\eps_0,\eps_0)\times I_0$.

Differentiating equation \eqref{eq:radial} with respect
to $\eps$ at $\eps=0$, we obtain
\[
\frac{\mathrm{d}}{\mathrm{d}\theta}
\left(
\left.
\frac{\partial r(\theta;r_0,\eps,\alpha)}
{\partial\eps}
\right|_{\eps=0}
\right)
=h_\alpha(r_0,\theta),
\]
with initial condition
\[
\left.
\frac{\partial r(0;r_0,\eps,\alpha)}
{\partial\eps}
\right|_{\eps=0}=0.
\]
Integration over $[0,2\pi]$ yields
\[
\begin{aligned}
\left.
\frac{\partial\Pi_{\eps,\alpha}(r)}
{\partial\eps}
\right|_{\eps=0}
&=\int_0^{2\pi}h_\alpha(r,\theta)\dd\theta\\
&=r\bigl(K_\alpha(r)+\lambda J_\alpha(r)
+2\pi\gamma\bigr)\\
&=rM_{\alpha,\lambda,\gamma}(r),
\end{aligned}
\]
where $K_\alpha(r)$ and $J_\alpha(r)$ are defined
in \eqref{eq:K} and \eqref{eq:J}, respectively.
The joint real analyticity of $\Pi_{\eps,\alpha}$
implies that $rM_{\alpha,\lambda,\gamma}(r)$
is real analytic on $I_0$.

Taylor's theorem gives
\[
\Pi_{\eps,\alpha}(r)
=r+\eps rM_{\alpha,\lambda,\gamma}(r)
+\eps^2R(\eps,r),
\]
where
\[
R(\eps,r)
=\int_0^1(1-t)
\left.
\frac{\partial^2\Pi_{s,\alpha}(r)}
{\partial s^2}
\right|_{s=t\eps}\dd t.
\]
By the joint real analyticity of $\Pi_{\eps,\alpha}$,
after decreasing $\eps_0$ if necessary,
the functions $R$ and
$\frac{\partial R}{\partial r}$
are uniformly bounded for
$r\in I$ and $|\eps|<\eps_0$.
Therefore,
\[
\left\|
\Pi_{\eps,\alpha}(r)-r
-\eps rM_{\alpha,\lambda,\gamma}(r)
\right\|_{C^1(I)}
\le C\eps^2,
\]
which proves \eqref{eq:poincare-expansion}.

Finally, set
\[
\Delta(\eps,r)=\Pi_{\eps,\alpha}(r)-r.
\]
Since $\Delta(0,r)=0$, we have
\[
\Delta(\eps,r)
=\eps\int_0^1
\left.
\frac{\partial\Delta(s,r)}{\partial s}
\right|_{s=t\eps}\dd t.
\]
The integral is jointly real analytic in
$(\eps,r)$ and equals
$rM_{\alpha,\lambda,\gamma}(r)$
at $\eps=0$.
Thus $\mathscr E(\eps,r)$ defines a
$C^1$ extension of
$(\Pi_{\eps,\alpha}(r)-r)/\eps$
to a neighborhood of $\{0\}\times I$.
\end{proof}

	\subsection{Estimates at ordinary radii}
	
	From now on, the polynomials $F$ and $G$ are fixed.
	
	\begin{lemma}\label{lem:ordinary}
		Let $q_1,\ldots,q_{N_{\rm ord}}$ be ordinary radii.
		Then there exist constants
		$C_{\rm ord},\beta_{\rm ord}>0$ such that
		\[
		|K_\alpha(q_j)|\le C_{\rm ord},
		\qquad
		J_\alpha(q_j)\ge-C_{\rm ord},
		\qquad j=1,\ldots,N_{\rm ord},
		\]
		for $0<\alpha<1$ and
		$0<\beta<\beta_{\rm ord}$,
		where $K_\alpha(\cdot)$ and $J_\alpha(\cdot)$
		are defined by \eqref{eq:K} and
		\eqref{eq:J}, respectively.
		The constants depend only on $F$, $G$,
		and the chosen radii.
	\end{lemma}
	
	\begin{proof}
		Fix $q_j$ and set
		\[
		Z_j=\{\theta\in\mathbb S^1:f(q_j,\theta)=0\}.
		\]
		The function $\theta\mapsto f(q_j,\theta)$ is real analytic and cannot
		vanish identically. Otherwise,
		\[
		f(q_j,\theta)=f_\theta(q_j,\theta)=0
		\qquad\text{for }\theta \in(0,2\pi),
		\]
		so the whole circle $r=q_j$ would consist of points of
		$\mathcal T(F)$, contradicting \ref{G2}.  Hence $Z_j$ is finite.
		Write
		\[
		Z_j=\{\theta_{j1},\ldots,\theta_{j\nu_j}\}.
		\]
		As $q_j$ is an ordinary radius,
		each zero $\theta_{j\ell}$ of $f(q_j,\cdot)$
		satisfies
		\begin{equation}\label{eq:ordinary-zero-properties}
			f_\theta(q_j,\theta_{j\ell})\ne0,
			\qquad
			g(q_j,\theta_{j\ell})\ne0,
			\qquad \ell=1,\ldots,\nu_j.
		\end{equation}
		For each $\theta_{j\ell}$, set
		\[
		\sigma_{j\ell}
		=\operatorname{sgn}f_\theta(q_j,\theta_{j\ell})
		\]
		and define
		\begin{equation*}
			u=\varphi_{j\ell}(\theta)
			=\sigma_{j\ell}f(q_j,\theta).
		\end{equation*}
		By continuity, we may choose pairwise disjoint
neighborhoods $V_{j\ell}$ of $\theta_{j\ell}$
such that $\varphi_{j\ell}'(\theta)>0$ and
$g(q_j,\theta)\ne0$ on each $V_{j\ell}$.
The Inverse Function Theorem then implies that
$\varphi_{j\ell}$ has a smooth local inverse
on each of these neighborhoods.

Choose $\eta_{j\ell}>0$ sufficiently small and set
\[
U_{j\ell}
=
\left\{
\theta\in V_{j\ell}:
|\varphi_{j\ell}(\theta)|<\eta_{j\ell}
\right\}.
\]
Then
\[
\varphi_{j\ell}:
U_{j\ell}\longrightarrow
(-\eta_{j\ell},\eta_{j\ell})
\]
is a diffeomorphism. Denote its inverse by
\begin{equation}\label{tran:u}
\theta=\vartheta_{j\ell}(u).
\end{equation}
Noting that $\sigma_{j\ell}^2=1$, we have
		\begin{equation}\label{eq:simple-zero-coordinate}
			f(q_j,\vartheta_{j\ell}(u))
			=\sigma_{j\ell}u,
			\qquad
			\dd\theta
			=
			\frac{\dd u}
			{\sigma_{j\ell}
				f_\theta(q_j,\vartheta_{j\ell}(u))}.
		\end{equation}
		We now estimate the contribution of $U_{j\ell}$
		to $K_\alpha(q_j)$. By the change of variables
		\eqref{tran:u} and \eqref{eq:simple-zero-coordinate},
		one has
		\[
		\begin{aligned}
			K_{j\ell,\alpha}(q_j)
			&=-\int_{U_{j\ell}}
			\frac{f(q_j,\theta)f_{\theta\theta}(q_j,\theta)}
			{f(q_j,\theta)^2+\alpha g(q_j,\theta)^2+\alpha^2}
			\,\dd\theta\\
			&=-\int_{-\eta_{j\ell}}^{\eta_{j\ell}}
			\frac{
				u \frac{f_{\theta\theta}(q_j,\vartheta_{j\ell}(u))}{f_\theta(q_j,\vartheta_{j\ell}(u))}
			}{
				u^2+\alpha g(q_j,\vartheta_{j\ell}(u))^2+\alpha^2
			}
			\,\dd u.
		\end{aligned}
		\]
		By \eqref{eq:ordinary-zero-properties},
		\[
		g(q_j,\vartheta_{j\ell}(0))
		=g(q_j,\theta_{j\ell})\ne0.
		\]
		Moreover, the functions
		\[
		u\longmapsto g(q_j,\vartheta_{j\ell}(u)),
		\qquad
		u\longmapsto
		\frac{f_{\theta\theta}(q_j,\vartheta_{j\ell}(u))}
		{f_\theta(q_j,\vartheta_{j\ell}(u))}
		\]
		are $C^1$ on $[-\eta_{j\ell},\eta_{j\ell}]$.
		Hence Lemma~\ref{lem:uniform-cancel}
		gives a constant $C_{j\ell}>0$ such that
		\[
		|K_{j\ell,\alpha}|\le C_{j\ell},
		\qquad 0<\alpha<1.
		\]
		
		We next estimate the part of $K_\alpha(q_j)$ away from the zeros of
		$f(q_j,\cdot)$.  Set
		\[
		U_j^{\rm reg}
		=
		\mathbb S^1\setminus
		\bigcup_{\ell=1}^{\nu_j}U_{j\ell}.
		\]
		The arcs $U_{j\ell}$ may be chosen sufficiently small so that
		$U_j^{\rm reg}$ is nonempty.  Since $U_j^{\rm reg}$ is compact and contains no zero
		of $f(q_j,\cdot)$, we set
		\[
		d_j
		=
		\min_{\theta\in U_j^{\rm reg}}
		|f(q_j,\theta)|>0,\qquad
		B_j
		=
		\max_{\theta\in\mathbb S^1}
		|f_{\theta\theta}(q_j,\theta)|<\infty.
		\]
		Using
		\[
		f(q_j,\theta)^2+\alpha g(q_j,\theta)^2+\alpha^2
		\ge f(q_j,\theta)^2,
		\]
		the contribution of $U_j^{\rm reg}$ satisfies
		\[
		\begin{aligned}
			\left|
			\int_{U_j^{\rm reg}}
			\frac{f(q_j,\theta)f_{\theta\theta}(q_j,\theta)}
			{f(q_j,\theta)^2+\alpha g(q_j,\theta)^2+\alpha^2}
			\dd\theta
			\right|
			&\le
			\int_{U_j^{\rm reg}}
			\frac{|f_{\theta\theta}(q_j,\theta)|}
			{|f(q_j,\theta)|}\dd\theta\\
			&\le
			\frac{2\pi B_j}{d_j}
			=:C_j^{\rm reg}.
		\end{aligned}
		\]
		Therefore, if $\nu_j\ge1$, set
		\[
		C_j^K
		=
		\sum_{\ell=1}^{\nu_j}C_{j\ell}+C_j^{\rm reg}.
		\]
		Then
		\begin{equation}\label{eq:ordinary-K-bound}
			|K_\alpha(q_j)|\le C_j^K,
			\qquad
			0<\alpha<1.
		\end{equation}
		If $\nu_j=0$, the whole circle is the regular part, and we set
		$C_j^K=C_j^{\rm reg},$
		so that \eqref{eq:ordinary-K-bound} remains valid.
		
		We now estimate $J_\alpha(q_j)$.  If at least one of the sets $Z_j$ is
		nonempty, define
		\[
		b_*
		=
		\min_{\substack{1\le j\le N_{\rm ord}\\1\le\ell\le\nu_j}}
		\ \min_{\theta\in\overline U_{j\ell}}
		|g(q_j,\theta)|>0.
		\]
		Set
		$\beta_{\rm ord}=\frac{b_*^2}{2}.$
		Then, for $0<\beta<\beta_{\rm ord}$,
		\[
		g(q_j,\theta)^2-\beta
		\ge
		b_*^2-\beta_{\rm ord}
		=
		\frac{b_*^2}{2}>0
		\]
		on  $U_{j\ell}$.  By the definition of $J_\alpha$
in \eqref{eq:J}, the contribution from
$U_{j\ell}$ to $J_\alpha(q_j)$ is positive.
		
		On $U_j^{\rm reg}$, only the points satisfying
		\[
		g(q_j,\theta)^2-\beta<0
		\]
		can contribute negatively.  At such points,
		\[
		f(q_j,\theta)^2+\alpha g(q_j,\theta)^2+\alpha^2
		\ge f(q_j,\theta)^2,
		\]
		which implies
		\[
		\frac{g(q_j,\theta)^2-\beta}{f(q_j,\theta)^2+\alpha g(q_j,\theta)^2+\alpha^2}
		\ge \frac{g(q_j,\theta)^2-\beta}{f(q_j,\theta)^2} \ge -\frac{\beta}{f(q_j,\theta)^2}\ge
		-\frac{\beta_{\rm ord}}{d_j^2}.
		\]
		We obtain
		\begin{equation}\label{eq:ordinary-J-bound}
			J_\alpha(q_j)
			\ge
			-\frac{2\pi\beta_{\rm ord}}{d_j^2}.
		\end{equation}
		If all the sets $Z_j$ are empty, we simply set $\beta_{\rm ord}=1$. In this case, every circle $r=q_j$ is entirely regular, and the same
		estimate \eqref{eq:ordinary-J-bound} holds with this choice of
		$\beta_{\rm ord}$.
		
		Finally, define
		\[
		C_{\rm ord}
		=
		\max_{1\le j\le N_{\rm ord}}
		\left\{
		C_j^K,\,
		\frac{2\pi\beta_{\rm ord}}{d_j^2}
		\right\}.
		\]
		Then, for $0<\alpha<1$ and $
		0<\beta<\beta_{\rm ord}$,
		we have simultaneously
		\[
		|K_\alpha(q_j)|\le C_{\rm ord},
		\qquad
		J_\alpha(q_j)\ge-C_{\rm ord},
		\qquad
		j=1,\ldots,N_{\rm ord}.
		\]
	\end{proof}
	
	\subsection{Estimates at circular tangencies}
	
	We next estimate $K_\alpha$ and $J_\alpha$ at the radii corresponding to
	circular tangencies of $F=0$.
	\begin{lemma}\label{lem:tangency-peak}
		Fix $\beta>0$. Then there exist constants
		$c_{\rm tan},C_{\rm tan}>0$ such that
		\[
		\begin{aligned}
			-C_{\rm tan}\alpha^{-1/4}
			\le K_\alpha(r_t)
			\le -c_{\rm tan}\alpha^{-1/4}+C_{\rm tan},\qquad
			|J_\alpha(r_t)|
			\le C_{\rm tan}\alpha^{-3/4},
		\end{aligned}
		\]
		for $0<\alpha<1$ and
		$p_t=(r_t\cos\theta_t,r_t\sin\theta_t)\in\mathcal T(F)$,
		where $K_\alpha$ and $J_\alpha$ are defined by
		\eqref{eq:K} and \eqref{eq:J}, respectively.
		The constants depend only on $F$, $G$, and $\beta$.
	\end{lemma}
	
	\begin{proof}
		Fix
		\[
		p_t=(r_t\cos\theta_t,r_t\sin\theta_t)
		\in\mathcal T(F).
		\]
		By the definition of $\mathcal T(F)$,
		\[
		f(r_t,\theta_t)=0,
		\qquad
		f_\theta(r_t,\theta_t)=0,
		\]
		while \ref{G2} gives
		\[a_t:=f_{\theta\theta}(r_t,\theta_t)\ne0.\]
		Moreover, \ref{G4} implies
		$
		g(r_t,\theta_t)\ne0.$
		
		By continuity, there exists $\eta_t>0$ such that, for
		$|s|\le\eta_t$,
		\begin{equation}\label{eq:tangency-local-derivative-bounds}
			\frac{|a_t|}{2}
			\le
			|f_{\theta\theta}(r_t,\theta_t+s)|
			\le
			\frac{3|a_t|}{2},
			\qquad
			\operatorname{sgn}
			f_{\theta\theta}(r_t,\theta_t+s)
			=
			\operatorname{sgn}a_t,
		\end{equation}
		and
		\begin{equation}\label{eq:tangency-local-g-bounds}
			\frac{|g(r_t,\theta_t)|}{2}
			\le
			|g(r_t,\theta_t+s)|
			\le
			\frac{3|g(r_t,\theta_t)|}{2}.
		\end{equation}
		
		Since
		\[
		f(r_t,\theta_t)
		=f_\theta(r_t,\theta_t)=0,
		\]
		Taylor's formula with integral remainder gives
		\begin{equation}\label{eq:frtthetats}
			\begin{aligned}
				f(r_t,\theta_t+s)
				&=
				\int_0^s
				(s-u)f_{\theta\theta}(r_t,\theta_t+u)\dd u\\
				&=
				s^2\int_0^1
				(1-v)f_{\theta\theta}(r_t,\theta_t+vs)\dd v,
			\end{aligned}
		\end{equation}
		where the second equality follows from the change of variables
		$u=vs$.
		By \eqref{eq:tangency-local-derivative-bounds},
		$f_{\theta\theta}(r_t,\theta_t+vs)$ has the same sign as $a_t$ for
		$|s|\le\eta_t$. Using
		$
		\int_0^1(1-v)\dd v=\frac12,
		$
		we obtain
		\begin{equation}\label{eq:tangency-f-bounds}
			\frac{|a_t|}{4}s^2
			\le
			|f(r_t,\theta_t+s)|
			\le
			\frac{3|a_t|}{4}s^2
		\end{equation}
		from \eqref{eq:tangency-local-derivative-bounds} and \eqref{eq:frtthetats}.
		Moreover,
		$f(r_t,\theta_t+s)$ and
		$f_{\theta\theta}(r_t,\theta_t+s)$ have the same sign from \eqref{eq:frtthetats}. Hence
		\begin{equation}\label{eq:tangency-product-bounds}
			\frac{|a_t|^2}{8}s^2
			\le
			f(r_t,\theta_t+s)
			f_{\theta\theta}(r_t,\theta_t+s)
			\le
			\frac{9|a_t|^2}{8}s^2.
		\end{equation}
		Set
		\[
		\underline d_t
		=
		\min\left\{
		\frac{|a_t|^2}{16},
		\frac{|g(r_t,\theta_t)|^2}{4}
		\right\}>0,\qquad
		\overline d_t
		=
		\max\left\{
		\frac{9|a_t|^2}{16},
		\frac{9|g(r_t,\theta_t)|^2}{4}+1
		\right\}.
		\]
		Combining \eqref{eq:tangency-local-g-bounds} and
		\eqref{eq:tangency-f-bounds} yields
		\begin{equation}\label{eq:tangency-denominator-comparison}
			\underline d_t(s^4+\alpha)
			\le
			f(r_t,\theta_t+s)^2
			+\alpha g(r_t,\theta_t+s)^2
			+\alpha^2
			\le
			\overline d_t(s^4+\alpha)
		\end{equation}
		for $|s|\le\eta_t$.
		
		Let
		\[
		U_t
		=
		\{\theta_t+s:|s|<\eta_t\}.
		\]
		Using the local angular coordinate
		\[
		s=\theta-\theta_t,
		\]
		the contribution of $U_t$ to $K_\alpha(r_t)$ is
		\[
		K_{t,\alpha}^{\rm loc}
		=
		-\int_{-\eta_t}^{\eta_t}
		\frac{
			f(r_t,\theta_t+s)
			f_{\theta\theta}(r_t,\theta_t+s)}
		{
			f(r_t,\theta_t+s)^2
			+\alpha g(r_t,\theta_t+s)^2
			+\alpha^2}
		\dd s.
		\]
		By \eqref{eq:tangency-product-bounds}, the numerator is nonnegative on
		$[-\eta_t,\eta_t]$. Together with
		\eqref{eq:tangency-denominator-comparison}, this gives
		\[
		\frac{|a_t|^2}{8\overline d_t}
		\frac{s^2}{s^4+\alpha}
		\le
		\frac{
			f(r_t,\theta_t+s)
			f_{\theta\theta}(r_t,\theta_t+s)}
		{
			f(r_t,\theta_t+s)^2
			+\alpha g(r_t,\theta_t+s)^2
			+\alpha^2}
		\le
		\frac{9|a_t|^2}{8\underline d_t}
		\frac{s^2}{s^4+\alpha}.
		\]
		By Lemma~\ref{lem:comparison-integrals}, there exist
		$c_{\eta_t,1},C_{\eta_t,1}>0$ such that
		\[
		c_{\eta_t,1}\alpha^{-1/4}
		\le
		\int_{-\eta_t}^{\eta_t}
		\frac{s^2}{s^4+\alpha}\dd s
		\le
		C_{\eta_t,1}\alpha^{-1/4},
		\qquad
		0<\alpha<1.
		\]
		Therefore,
		\begin{equation}\label{eq:tangency-K-local}
			K_{t,\alpha}^{\rm loc}
			\le
			-c_t^{\rm loc}\alpha^{-1/4},
			\qquad
			c_t^{\rm loc}
			:=
			\frac{|a_t|^2c_{\eta_t,1}}
			{8\overline d_t}>0,
		\end{equation}
		and
		\begin{equation}\label{eq:tangency-K-local-absolute}
			|K_{t,\alpha}^{\rm loc}|
			\le
			C_t^{\rm loc}\alpha^{-1/4},
			\qquad
			C_t^{\rm loc}
			:=
			\frac{9|a_t|^2C_{\eta_t,1}}
			{8\underline d_t}.
		\end{equation}
		
		We now consider the remaining zeros of
		$\theta\mapsto f(r_t,\theta)$.  This function is not identically zero.
		Otherwise, the circle $r=r_t$ would contain infinitely many points of
		$\mathcal T(F)$.  Hence the zeros outside $U_t$ form a finite set
		\[
		\{\theta_{t1},\ldots,\theta_{t\nu_t}\}.
		\]
		By \ref{G4}, each zero $\theta_{t\ell}$
		satisfies
		\begin{equation}\label{eq:tangency-other-zero-properties}
			f_\theta(r_t,\theta_{t\ell})\ne0,
			\qquad
			g(r_t,\theta_{t\ell})\ne0.
		\end{equation}

		For each $\theta_{t\ell}$, apply the same method used in the proof of Lemma~\ref{lem:ordinary},
		as in \eqref{eq:simple-zero-coordinate}.  After choosing a sufficiently
		small arc $U_{t\ell}$ around $\theta_{t\ell}$, disjoint from $U_t$ and
		from the other such arcs, we may set
		\[
		\sigma_{t\ell}
		=
		\operatorname{sgn}
		f_\theta(r_t,\theta_{t\ell}),
		\qquad
		u=\sigma_{t\ell}f(r_t,\theta),
		\]
		and write
		$\theta=\vartheta_{t\ell}(u)$. Similarly, we have
		\[
		f(r_t,\vartheta_{t\ell}(u))
		=
		\sigma_{t\ell}u,
		\qquad
		\dd\theta
		=
		\frac{\dd u}
		{\sigma_{t\ell}
			f_\theta(r_t,\vartheta_{t\ell}(u))},
		\]
		for $|u|\le\eta_{t\ell}$.
		
		Consequently, the contribution of $U_{t\ell}$ to $K_\alpha(r_t)$ is
		\[
		K_{t\ell,\alpha}^{\rm simp}
		=
		-\int_{-\eta_{t\ell}}^{\eta_{t\ell}}
		\frac{
			u\,
			\dfrac{
				f_{\theta\theta}(r_t,\vartheta_{t\ell}(u))}
			{f_\theta(r_t,\vartheta_{t\ell}(u))}
		}
		{
			u^2
			+\alpha g(r_t,\vartheta_{t\ell}(u))^2
			+\alpha^2
		}
		\dd u.
		\]
		By \eqref{eq:tangency-other-zero-properties}, the functions
		\[
		u\longmapsto g(r_t,\vartheta_{t\ell}(u)),
		\qquad
		u\longmapsto
		\frac{
			f_{\theta\theta}(r_t,\vartheta_{t\ell}(u))}
		{f_\theta(r_t,\vartheta_{t\ell}(u))}
		\]
		are $C^1$ on $[-\eta_{t\ell},\eta_{t\ell}]$.  Hence Lemma~\ref{lem:uniform-cancel} gives constants
		$C_{t\ell}^K>0$ such that
		\begin{equation*}
			|K_{t\ell,\alpha}^{\rm simp}|
			\le
			C_{t\ell}^K,
			\qquad
			0<\alpha<1.
		\end{equation*}
		
		Let
		\[
		U_t^{\rm reg}
		=
		\mathbb S^1
		\setminus
		\left(
		U_t\cup
		\bigcup_{\ell=1}^{\nu_t}U_{t\ell}
		\right).
		\]
		Set
		\[
		d_t^{\rm reg}
		=
		\min_{\theta\in U_t^{\rm reg}}
		|f(r_t,\theta)|>0,\qquad B_t^f
		=
		\max_{\theta\in\mathbb S^1}
		|f_{\theta\theta}(r_t,\theta)|.
		\]
		Then
		\begin{equation*}
			|K_{t,\alpha}^{\rm reg}|
			\le
			\int_{U_t^{\rm reg}}
			\frac{|f_{\theta\theta}(r_t,\theta)|}
			{|f(r_t,\theta)|}
			\dd\theta
			\le
			\frac{2\pi B_t^f}{d_t^{\rm reg}}
			=:C_t^{K,\rm reg}.
		\end{equation*}
		
		Set
		\[
		C_t^{K,\rm rem}
		=
		\sum_{\ell=1}^{\nu_t}C_{t\ell}^K
		+
		C_t^{K,\rm reg}.
		\]
		We have
		\[
		K_\alpha(r_t)
		=
		K_{t,\alpha}^{\rm loc}
		+
		\sum_{\ell=1}^{\nu_t}
		K_{t\ell,\alpha}^{\rm simp}
		+
		K_{t,\alpha}^{\rm reg}.
		\]
		By \eqref{eq:tangency-K-local} and \eqref{eq:tangency-K-local-absolute}, one has
		\[
		-C_t^{\rm loc}\alpha^{-1/4}
		-
		C_t^{K,\rm rem}\le K_\alpha(r_t)
		\le
		-c_t^{\rm loc}\alpha^{-1/4}
		+
		C_t^{K,\rm rem}.
		\]
		Since $1\le\alpha^{-1/4}$ for $0<\alpha<1$,
		\begin{equation}\label{eq:tangency-K-final}
			-\bigl(
			C_t^{\rm loc}+C_t^{K,\rm rem}
			\bigr)\alpha^{-1/4}
			\le
			K_\alpha(r_t)
			\le
			-c_t^{\rm loc}\alpha^{-1/4}
			+
			C_t^{K,\rm rem}.
		\end{equation}
		
		It remains to estimate $J_\alpha(r_t)$.  Set
		\[
		B_{t,\beta}
		=
		\max_{\theta\in\mathbb S^1}
		|g(r_t,\theta)^2-\beta|.
		\]
		On $U_t$,
		\[
		J_{t,\alpha}^{\rm loc}
		=
		\int_{-\eta_t}^{\eta_t}
		\frac{
			g(r_t,\theta_t+s)^2-\beta}
		{
			f(r_t,\theta_t+s)^2
			+\alpha g(r_t,\theta_t+s)^2
			+\alpha^2}
		\dd s.
		\]
		By \eqref{eq:tangency-denominator-comparison} and
		Lemma~\ref{lem:comparison-integrals},
		\[
		|J_{t,\alpha}^{\rm loc}|
		\le
		\frac{B_{t,\beta}}{\underline d_t}
		\int_{-\eta_t}^{\eta_t}
		\frac{\dd s}{s^4+\alpha}
		\le
		C_t^{J,\rm loc}\alpha^{-3/4},
		\]
		where
		\[
		C_t^{J,\rm loc}
		:=
		\frac{B_{t,\beta}C_{\eta_t,2}}
		{\underline d_t}
		\]
		for a suitable $C_{\eta_t,2}$.
		
		For each remaining simple zero $\theta_{t\ell}$, set
		\begin{equation}\label{atlbtl}
			a_{t\ell}
			=
			\min_{\theta\in\overline U_{t\ell}}
			|f_\theta(r_t,\theta)|>0,
			\qquad
			b_{t\ell}
			=
			\min_{\theta\in\overline U_{t\ell}}
			|g(r_t,\theta)|>0.
		\end{equation}
		Using the same change of variables as above,
		\[
		J_{t\ell,\alpha}^{\rm simp}
		=
		\int_{-\eta_{t\ell}}^{\eta_{t\ell}}
		\frac{
			g(r_t,\vartheta_{t\ell}(u))^2-\beta}
		{
			u^2
			+\alpha g(r_t,\vartheta_{t\ell}(u))^2
			+\alpha^2}
		\frac{\dd u}
		{\sigma_{t\ell}
			f_\theta(r_t,\vartheta_{t\ell}(u))}.
		\]
		By \eqref{atlbtl},
		we obtain
		\[
		|J_{t\ell,\alpha}^{\rm simp}|\le
		\frac{B_{t,\beta}}{a_{t\ell}}
		\int_{-\eta_{t\ell}}^{\eta_{t\ell}}
		\frac{\dd u}
		{u^2+\alpha b_{t\ell}^2}\le
		\frac{B_{t,\beta}}{a_{t\ell}}
		\int_{-\infty}^{\infty}
		\frac{\dd u}
		{u^2+\alpha b_{t\ell}^2}=
		\frac{\pi B_{t,\beta}}
		{a_{t\ell}b_{t\ell}}
		\alpha^{-1/2}.
		\]
		Thus, 
		\begin{equation*}
			|J_{t\ell,\alpha}^{\rm simp}|
			\le
			C_{t\ell}^J\alpha^{-1/2}
		\end{equation*} holds, where
		\[
		C_{t\ell}^J
		:=
		\frac{\pi B_{t,\beta}}
		{a_{t\ell}b_{t\ell}}.
		\]
		
		On $U_t^{\rm reg}$,
		\[
		|J_{t,\alpha}^{\rm reg}|
		\le
		\int_{U_t^{\rm reg}}
		\frac{|g(r_t,\theta)^2-\beta|}
		{f(r_t,\theta)^2}
		\dd\theta
		\le
		\frac{2\pi B_{t,\beta}}
		{(d_t^{\rm reg})^2}
		=:C_t^{J,\rm reg}.
		\]
		Consequently,
		\begin{align}
			|J_\alpha(r_t)|
			\le
			C_t^{J,\rm loc}\alpha^{-3/4}
			+
			\left(
			\sum_{\ell=1}^{\nu_t}
			C_{t\ell}^J
			\right)\alpha^{-1/2}
			+
			C_t^{J,\rm reg}
			\le
			C_t^J\alpha^{-3/4},
			\label{eq:tangency-J-final}
		\end{align}
		where
		\[
		C_t^J
		:=
		C_t^{J,\rm loc}
		+
		\sum_{\ell=1}^{\nu_t}C_{t\ell}^J
		+
		C_t^{J,\rm reg}.
		\]
		Here we used
		\[
		\alpha^{-1/2}\le\alpha^{-3/4},
		\qquad
		1\le\alpha^{-3/4},
		\qquad
		0<\alpha<1.
		\]
		
		For this fixed tangency, set
		\[
		c_t=c_t^{\rm loc},
		\qquad
		C_t
		=
		\max\left\{
		C_t^{\rm loc}+C_t^{K,\rm rem},
		C_t^J
		\right\}.
		\]
		Since $\mathcal T(F)$ is finite by \ref{G2}, define
		\[
		c_{\rm tan}
		=
		\min_{p_t\in\mathcal T(F)}
		c_t>0,
		\qquad
		C_{\rm tan}
		=
		\max_{p_t\in\mathcal T(F)}
		C_t<\infty.
		\]
		Then \eqref{eq:tangency-K-final} and
		\eqref{eq:tangency-J-final} give the  estimates uniformly for
		all $p_t\in\mathcal T(F)$.
	\end{proof}
	
	\subsection{Estimates at intersections}
	\begin{lemma}\label{lem:intersection-peak}
		Fix $\beta>0$. Then there exist constants
		$c_{\rm int},C_{\rm int}>0$ such that
		\[
		\begin{aligned}
			-C_{\rm int}\alpha^{-1}
			\le J_\alpha(r_x)
			\le -c_{\rm int}\alpha^{-1}
			+C_{\rm int}\alpha^{-1/2},\qquad
			|K_\alpha(r_x)|
			\le C_{\rm int}(1+|\log\alpha|),
		\end{aligned}
		\]
		for $0<\alpha<1$ and
		$p_x=(r_x\cos\theta_x,r_x\sin\theta_x)\in\calX(F,G)$,
		where $K_\alpha$ and $J_\alpha$ are defined by
		\eqref{eq:K} and \eqref{eq:J}, respectively.
		The constants depend only on $F$, $G$, and $\beta$.
	\end{lemma}
	\begin{proof}
		Fix
		\[
		p_x=(r_x\cos\theta_x,r_x\sin\theta_x)
		\in\mathcal X(F,G).
		\]
		Since $p_x\in\mathcal X(F,G)$,
		\begin{equation}\label{fx=gx=0}
			f(r_x,\theta_x)=0,
			\qquad
			g(r_x,\theta_x)=0.
		\end{equation}
		Moreover, \ref{G4} implies
		\[
		a_x:=f_\theta(r_x,\theta_x)\ne0.
		\]
		
		By continuity of $f_\theta$ and $g_\theta$, we may choose
		$\eta_x>0$ and $L_x>0$ such that, for $|s|\le\eta_x$,
		\begin{equation*}
			\frac{|a_x|}{2}
			\le
			|f_\theta(r_x,\theta_x+s)|
			\le
			\frac{3|a_x|}{2},
			\qquad
			\operatorname{sgn}
			f_\theta(r_x,\theta_x+s)
			=
			\operatorname{sgn}a_x,
		\end{equation*}
		and
		\begin{equation}\label{eq:intersection-g-derivative-bound}
			|g_\theta(r_x,\theta_x+s)|
			\le L_x,
			\qquad
			L_x^2\eta_x^2\le\frac{\beta}{2}.
		\end{equation}
		We have
		\[
		f(r_x,\theta_x+s)
		=
		s\int_0^1
		f_\theta(r_x,\theta_x+vs)\dd v
		\]
		and
		\[
		g(r_x,\theta_x+s)
		=
		s\int_0^1
		g_\theta(r_x,\theta_x+vs)\dd v
		\]
		from \eqref{fx=gx=0}.
		Consequently,
		\begin{equation}\label{eq:intersection-linear-bounds}
			\frac{|a_x|}{2}|s|
			\le
			|f(r_x,\theta_x+s)|
			\le
			\frac{3|a_x|}{2}|s|,
			\qquad
			|g(r_x,\theta_x+s)|
			\le
			L_x|s|.
		\end{equation}
		In particular, by \eqref{eq:intersection-g-derivative-bound} and \eqref{eq:intersection-linear-bounds},
		\begin{equation}\label{eq:intersection-numerator-bounds}
			-\beta
			\le
			g(r_x,\theta_x+s)^2-\beta
			\le
			-\frac{\beta}{2},
			\qquad
			|s|\le\eta_x.
		\end{equation}
		
		Define
		\[
		\underline d_x
		=
		\min\left\{
		\frac{|a_x|^2}{4},\,1
		\right\}>0,\qquad
		\overline d_x
		=
		\max\left\{
		\frac{9|a_x|^2}{4}+L_x^2,\,1
		\right\}.
		\]
		Then \eqref{eq:intersection-linear-bounds} yields
		\begin{equation}\label{eq:intersection-denominator-comparison}
			\underline d_x(s^2+\alpha^2)
			\le
			f(r_x,\theta_x+s)^2
			+\alpha g(r_x,\theta_x+s)^2
			+\alpha^2
			\le
			\overline d_x(s^2+\alpha^2)
		\end{equation}
		for $|s|\le\eta_x$.
		
		Let
		\[
		U_x
		=
		\{\theta_x+s:|s|<\eta_x\}.
		\]
		Since
		$f_\theta(r_x,\theta_x)\ne0$, $f(r_x,\theta)$ is not constant.
		Hence its zeros outside $U_x$ form a finite set
		\[
		\{\theta_{x1},\ldots,\theta_{x\nu_x}\}.
		\]
		By \ref{G4}, no other tangency or intersection lies on the same
		circle $r=r_x$, which yields
		\begin{equation}\label{eq:intersection-other-zero-properties}
			f_\theta(r_x,\theta_{x\ell})\ne0,
			\qquad
			g(r_x,\theta_{x\ell})\ne0,
			\qquad
			\ell=1,\ldots,\nu_x.
		\end{equation}
		
		For each zero $\theta_{x\ell}$, apply the same
		method as in the proof of
		Lemma~\ref{lem:ordinary},
		as in \eqref{eq:simple-zero-coordinate}.  We may choose pairwise
		disjoint arcs $U_{x\ell}$, also disjoint from $U_x$, and write
		\[
		\sigma_{x\ell}
		=
		\operatorname{sgn}
		f_\theta(r_x,\theta_{x\ell}),
		\]
		with 
		\[
		\theta=\vartheta_{x\ell}(u),
		\qquad
		-\eta_{x\ell}\le u\le\eta_{x\ell},
		\]
		such that
		\begin{equation}\label{eq:intersection-simple-coordinate}
			f(r_x,\vartheta_{x\ell}(u))
			=
			\sigma_{x\ell}u,
			\qquad
			\dd\theta
			=
			\frac{\dd u}
			{\sigma_{x\ell}
				f_\theta(r_x,\vartheta_{x\ell}(u))}.
		\end{equation}
		Set
		\begin{equation}\label{axlbxl}
			a_{x\ell}
			=
			\min_{\theta\in\overline U_{x\ell}}
			|f_\theta(r_x,\theta)|>0,
			\qquad
			b_{x\ell}
			=
			\min_{\theta\in\overline U_{x\ell}}
			|g(r_x,\theta)|>0.
		\end{equation}
		
		Finally, let
		\[
		U_x^{\rm reg}
		=
		\mathbb S^1
		\setminus
		\left(
		U_x\cup
		\bigcup_{\ell=1}^{\nu_x}U_{x\ell}
		\right).
		\]
		One has
		\[
		d_x^{\rm reg}
		:=
		\min_{\theta\in U_x^{\rm reg}}
		|f(r_x,\theta)|>0.
		\]
		Set also
		\[
		B_x^f
		=
		\max_{\theta\in\mathbb S^1}
		|f_{\theta\theta}(r_x,\theta)|,
		\qquad
		B_{x,\beta}
		=
		\max_{\theta\in\mathbb S^1}
		|g(r_x,\theta)^2-\beta|.
		\]
		
		We first estimate $J_\alpha(r_x)$.  Its contribution from the
		intersection arc $U_x$ is
		\[
		J_{x,\alpha}^{\rm loc}
		=
		\int_{-\eta_x}^{\eta_x}
		\frac{
			g(r_x,\theta_x+s)^2-\beta}
		{
			f(r_x,\theta_x+s)^2
			+\alpha g(r_x,\theta_x+s)^2
			+\alpha^2}
		\dd s.
		\]
		By \eqref{eq:intersection-numerator-bounds} and
		\eqref{eq:intersection-denominator-comparison},
		\[
		-\frac{\beta}{\underline d_x}
		\frac1{s^2+\alpha^2}
		\le
		\frac{
			g(r_x,\theta_x+s)^2-\beta}
		{
			f(r_x,\theta_x+s)^2
			+\alpha g(r_x,\theta_x+s)^2
			+\alpha^2}
		\le
		-\frac{\beta}{2\overline d_x}
		\frac1{s^2+\alpha^2}.
		\]
		It follows that
		\[
		-\frac{\beta}{\underline d_x}
		\int_{-\eta_x}^{\eta_x}
		\frac{\dd s}{s^2+\alpha^2}
		\le
		J_{x,\alpha}^{\rm loc}
		\le
		-\frac{\beta}{2\overline d_x}
		\int_{-\eta_x}^{\eta_x}
		\frac{\dd s}{s^2+\alpha^2}.
		\]
		By Lemma~\ref{lem:comparison-integrals}, there exist
		$c_{\eta_x,3},C_{\eta_x,3}>0$ such that
		\[
		c_{\eta_x,3}\alpha^{-1}
		\le
		\int_{-\eta_x}^{\eta_x}
		\frac{\dd s}{s^2+\alpha^2}
		\le
		C_{\eta_x,3}\alpha^{-1},
		\qquad
		0<\alpha<1.
		\]
		Therefore
		\begin{equation*}
			-C_x^{J,\rm loc}\alpha^{-1}
			\le
			J_{x,\alpha}^{\rm loc}
			\le
			-c_x^{J,\rm loc}\alpha^{-1},
		\end{equation*}
		where
		\[
		c_x^{J,\rm loc}
		:=
		\frac{\beta c_{\eta_x,3}}
		{2\overline d_x}>0,
		\qquad
		C_x^{J,\rm loc}
		:=
		\frac{\beta C_{\eta_x,3}}
		{\underline d_x}>0.
		\]
		
		At each remaining simple zero,
		\eqref{eq:intersection-simple-coordinate} gives
		\[
		J_{x\ell,\alpha}^{\rm simp}
		=
		\int_{-\eta_{x\ell}}^{\eta_{x\ell}}
		\frac{
			g(r_x,\vartheta_{x\ell}(u))^2-\beta}
		{
			u^2
			+\alpha g(r_x,\vartheta_{x\ell}(u))^2
			+\alpha^2}
		\frac{\dd u}
		{\sigma_{x\ell}
			f_\theta(r_x,\vartheta_{x\ell}(u))}.
		\]
		By \eqref{axlbxl},
		we obtain
		\[
		|J_{x\ell,\alpha}^{\rm simp}|\le
		\frac{B_{x,\beta}}{a_{x\ell}}
		\int_{-\eta_{x\ell}}^{\eta_{x\ell}}
		\frac{\dd u}
		{u^2+\alpha b_{x\ell}^2}\le
		\frac{B_{x,\beta}}{a_{x\ell}}
		\int_{-\infty}^{\infty}
		\frac{\dd u}
		{u^2+\alpha b_{x\ell}^2}=
		\frac{\pi B_{x,\beta}}
		{a_{x\ell}b_{x\ell}}
		\alpha^{-1/2}.
		\]
		Thus,
		\begin{equation*}
			|J_{x\ell,\alpha}^{\rm simp}|
			\le
			C_{x\ell}^J\alpha^{-1/2},
		\end{equation*} where
		\[
		C_{x\ell}^J
		:=
		\frac{\pi B_{x,\beta}}
		{a_{x\ell}b_{x\ell}}.
		\]
		On $U_x^{\rm reg}$,
		\begin{equation*}
			|J_{x,\alpha}^{\rm reg}|
			\le
			\int_{U_x^{\rm reg}}
			\frac{|g(r_x,\theta)^2-\beta|}
			{f(r_x,\theta)^2}\dd\theta
			\le
			\frac{2\pi B_{x,\beta}}
			{(d_x^{\rm reg})^2}
			=:C_x^{J,\rm reg}.
		\end{equation*}
		
		Define
		\[
		C_x^{J,\rm rem}
		=
		\sum_{\ell=1}^{\nu_x}C_{x\ell}^J
		+
		C_x^{J,\rm reg}
		\]
		and
		\[
		C_x^J
		=
		C_x^{J,\rm loc}
		+
		C_x^{J,\rm rem}.
		\]
		Using
		\[
		\alpha^{-1/2}\le\alpha^{-1},
		\qquad
		1\le\alpha^{-1},
		\qquad
		0<\alpha<1,
		\]
		we obtain
		\begin{equation}\label{eq:intersection-J-final}
			-C_x^J\alpha^{-1}
			\le
			J_\alpha(r_x)
			\le
			-c_x^{J,\rm loc}\alpha^{-1}
			+
			C_x^{J,\rm rem}\alpha^{-1/2}.
		\end{equation}
		
		We now estimate $K_\alpha(r_x)$.  On 	$U_x$,
		\[
		K_{x,\alpha}^{\rm loc}
		=
		-\int_{-\eta_x}^{\eta_x}
		\frac{
			f(r_x,\theta_x+s)
			f_{\theta\theta}(r_x,\theta_x+s)}
		{
			f(r_x,\theta_x+s)^2
			+\alpha g(r_x,\theta_x+s)^2
			+\alpha^2}
		\dd s.
		\]
		By \eqref{eq:intersection-linear-bounds},
		\[
		|f(r_x,\theta_x+s)|
		\le
		\frac{3|a_x|}{2}|s|,
		\]
		while
		\[
		|f_{\theta\theta}(r_x,\theta_x+s)|
		\le B_x^f.
		\]
		Together with the lower bound in
		\eqref{eq:intersection-denominator-comparison}, this gives
		\[
		|K_{x,\alpha}^{\rm loc}|
		\le
		\frac{3|a_x|B_x^f}
		{2\underline d_x}
		\int_{-\eta_x}^{\eta_x}
		\frac{|s|}{s^2+\alpha^2}\dd s.
		\]
By Lemma~\ref{lem:comparison-integrals},
\[
\int_{-\eta_x}^{\eta_x}
\frac{|s|}{s^2+\alpha^2}\dd s
\le C_{\eta_x,4}(1+|\log\alpha|),
\qquad 0<\alpha<1.
\]
Combining this with the preceding estimate,
we obtain
\[
|K_{x,\alpha}^{\rm loc}|
\le C_x^{K,\rm loc}(1+|\log\alpha|),
\]
where
\[
C_x^{K,\rm loc}
=\frac{3|a_x|B_x^f}
{2\underline d_x}C_{\eta_x,4}.
\]

		At every remaining simple zero,
		\eqref{eq:intersection-simple-coordinate} gives
		\[
		K_{x\ell,\alpha}^{\rm simp}
		=
		-\int_{-\eta_{x\ell}}^{\eta_{x\ell}}
		\frac{
			u\,
			\dfrac{
				f_{\theta\theta}(r_x,\vartheta_{x\ell}(u))}
			{f_\theta(r_x,\vartheta_{x\ell}(u))}
		}
		{
			u^2
			+\alpha g(r_x,\vartheta_{x\ell}(u))^2
			+\alpha^2}
		\dd u.
		\]
		The functions
		\[
		u\longmapsto
		g(r_x,\vartheta_{x\ell}(u)),\qquad
		u\longmapsto
		\frac{
			f_{\theta\theta}(r_x,\vartheta_{x\ell}(u))}
		{f_\theta(r_x,\vartheta_{x\ell}(u))}
		\]
		are $C^1$ on $[-\eta_{x\ell},\eta_{x\ell}]$,
		since $f_\theta(r_x,\theta)\neq0$  on $U_{x\ell}$ from \eqref{eq:intersection-other-zero-properties}.  Hence
		Lemma~\ref{lem:uniform-cancel} yields constants
		$C_{x\ell}^K>0$ such that
		\begin{equation*}
			|K_{x\ell,\alpha}^{\rm simp}|
			\le
			C_{x\ell}^K,
			\qquad
			0<\alpha<1.
		\end{equation*}
		
		On $U_x^{\rm reg}$,
		\begin{equation*}
			|K_{x,\alpha}^{\rm reg}|
			\le
			\int_{U_x^{\rm reg}}
			\frac{|f_{\theta\theta}(r_x,\theta)|}
			{|f(r_x,\theta)|}\dd\theta
			\le
			\frac{2\pi B_x^f}{d_x^{\rm reg}}
			=:C_x^{K,\rm reg}.
		\end{equation*}
		Set
		\[
		C_x^K
		=
		C_x^{K,\rm loc}
		+
		\sum_{\ell=1}^{\nu_x}C_{x\ell}^K
		+
		C_x^{K,\rm reg}.
		\]
		Using
		\[
		1\le1+|\log\alpha|,
		\]
		it follows that
		\begin{equation}\label{eq:intersection-K-final}
			|K_\alpha(r_x)|
			\le
			C_x^K(1+|\log\alpha|),
			\qquad
			0<\alpha<1.
		\end{equation}
		
		For the fixed intersection $p_x$, set
		\[
		c_x=c_x^{J,\rm loc},
		\qquad
		C_x=\max\{C_x^J,C_x^K\}.
		\]
		By \ref{G3}, the set $\mathcal X(F,G)$ is finite.  Hence
		\[
		c_{\rm int}
		:=
		\min_{p_x\in\mathcal X(F,G)}c_x>0,
		\qquad
		C_{\rm int}
		:=
		\max_{p_x\in\mathcal X(F,G)}C_x<\infty.
		\]
		Finally, \eqref{eq:intersection-J-final} and
		\eqref{eq:intersection-K-final} give the estimates uniformly
		for all $p_x\in\mathcal X(F,G)$.
	\end{proof}

	\subsection{Proof of Theorem~\ref{thm:main}}
	
	\begin{proof}[Proof of \cref{thm:main}]
		Fix $k\ge1$ and let $F$ and $G$ be any pair of polynomials satisfying Assumption~\ref{ass:geometry}. 

		Let
		\[
		0<r_1<\cdots<r_{2k^2}
		\]
		be the special radii, arranged in increasing order.  Choose ordinary
		radii
		\[
		0<q_0<r_1<q_1<r_2<\cdots
		<q_{2k^2-1}<r_{2k^2}<q_{2k^2}.
		\]
		For instance, we may take
		\[
		q_0=\frac{r_1}{2},
		\qquad
		q_j=\frac{r_j+r_{j+1}}{2}
		\quad
		(1\le j<2k^2),
		\qquad
		q_{2k^2}=r_{2k^2}+1.
		\]
		
		%
		
		Applying Lemma~\ref{lem:ordinary} to the
		finite family $q_0,\ldots,q_{2k^2}$,
		we obtain constants $C_{\rm ord}>0$
		and $\beta_{\rm ord}>0$.
		Fix $0<\beta<\beta_{\rm ord}$.
		Then, for $0<\alpha<1$ and
		$j=0,\ldots,2k^2$,
		\[
		K_\alpha(q_j)\ge-C_{\rm ord},
		\qquad
		J_\alpha(q_j)\ge-C_{\rm ord}.
		\]

		Choose $\Gamma_0>0$ such that
		\begin{equation*}
			2\pi\Gamma_0>2C_{\rm ord}+2.
		\end{equation*}
		The estimates in
		Lemmas~\ref{lem:tangency-peak} and \ref{lem:intersection-peak} show that the dominant
		negative terms at tangency and intersection radii have orders
		$\alpha^{-1/4}$ and $\lambda\alpha^{-1}$, respectively.  We therefore set $\lambda=\alpha^{3/4}$,
		so that both contributions have order $\alpha^{-1/4}$.
		
		Let temporarily
		\[
		\gamma\in[\Gamma_0,\Gamma_0+1].
		\]
		For
		$0<\alpha<1,$
		we have
		\begin{align}
			M_{\alpha,\alpha^{3/4},\gamma}(q_j)
			&=
			K_\alpha(q_j)
			+\alpha^{3/4}J_\alpha(q_j)
			+2\pi\gamma
			\notag\\
			&\ge
			-C_{\rm ord}
			-C_{\rm ord}\alpha^{3/4}
			+2\pi\Gamma_0
			\notag\\
			&\ge
			-2C_{\rm ord}+2\pi\Gamma_0
			>2.
			\label{eq:ordinary-positive}
		\end{align}
		Thus the selected ordinary values are uniformly positive for
		$\gamma\in[\Gamma_0,\Gamma_0+1]$.
		
		We next estimate the special radii.  If $r_t$ is a tangency radius,
		then Lemma~\ref{lem:tangency-peak} gives, for
		$0<\alpha<1$,
		\begin{align*}
			M_{\alpha,\alpha^{3/4},\gamma}(r_t)
			&=
			K_\alpha(r_t)
			+\alpha^{3/4}J_\alpha(r_t)
			+2\pi\gamma\\
			&\le
			-c_{\rm tan}\alpha^{-1/4}
			+C_{\rm tan}
			+C_{\rm tan}
			+2\pi(\Gamma_0+1).
		\end{align*}
		Hence
		\begin{equation*}
			M_{\alpha,\alpha^{3/4},\gamma}(r_t)
			\le
			-c_{\rm tan}\alpha^{-1/4}
			+C_{\rm tan}^*,
		\end{equation*}
		where
		\[
		C_{\rm tan}^*
		:=
		2C_{\rm tan}+2\pi(\Gamma_0+1)
		\]
		is independent of $\alpha$ and $\gamma$.
		
		If $r_x$ is an intersection radius, then
		Lemma~\ref{lem:intersection-peak} gives, for
		$0<\alpha<1$,
		\begin{align*}
			M_{\alpha,\alpha^{3/4},\gamma}(r_x)
			&\le
			C_{\rm int}(1+|\log\alpha|)
			+\alpha^{3/4}
			\left(
			-c_{\rm int}\alpha^{-1}
			+C_{\rm int}\alpha^{-1/2}
			\right)
			+2\pi(\Gamma_0+1)
			\notag\\
			&=
			-c_{\rm int}\alpha^{-1/4}
			+C_{\rm int}(1+|\log\alpha|)
			+C_{\rm int}\alpha^{1/4}
			+2\pi(\Gamma_0+1).
		\end{align*}
		Since
		\[
		\alpha^{1/4}(1+|\log\alpha|)
		\to0
		\qquad (\alpha\to0),
		\]
		there exists $\alpha_0\in(0,1)$ such that,
		for 
		\begin{equation}\label{eq:alpha-final-choice}
			0<\alpha<\alpha_0,
		\end{equation}
		we have
		\begin{equation}\label{eq:special-negative-uniform}
			M_{\alpha,\alpha^{3/4},\gamma}(r_j)<-1,
			\qquad
			j=1,\ldots,2k^2,
		\end{equation}
		for 
		$\gamma\in[\Gamma_0,\Gamma_0+1]$.
		Together with \eqref{eq:ordinary-positive}, this gives a uniform
		alternating sign pattern at all selected ordinary and special radii.
		
		It remains to choose $\gamma$ so that the resulting zeros are simple.
		For the fixed $\alpha$ in \eqref{eq:alpha-final-choice}, define
		\[
		H_\alpha(r)
		=
		K_\alpha(r)+\alpha^{3/4}J_\alpha(r).
		\]
		By Lemma~\ref{lem:poincare}, $H_\alpha$ is real analytic on $(0,\infty)$.
		Moreover, $H_\alpha$ is not constant.  Indeed, taking
		$\gamma=\Gamma_0$ in
		\eqref{eq:ordinary-positive} and
		\eqref{eq:special-negative-uniform} gives
		\[
		H_\alpha(q_0)+2\pi\Gamma_0>2,
		\qquad
		H_\alpha(r_1)+2\pi\Gamma_0<-1,
		\]
		and hence
		\[
		H_\alpha(q_0)>H_\alpha(r_1).
		\]
The derivative of the nonconstant real analytic function
$H_\alpha$ has only finitely many zeros on the compact
interval $[q_0,q_{2k^2}]\subset(0,\infty)$.
Consequently, the set

		\[
		\mathcal B_{H_\alpha}
		=
		\left\{
		-\frac{H_\alpha(c)}{2\pi}:
		c\in[q_0,q_{2k^2}],\
		H_\alpha'(c)=0
		\right\}
		\]
		is finite. Choose
		$\gamma\in
		[\Gamma_0,\Gamma_0+1]\setminus\mathcal B_{H_\alpha}$.
		For this choice, every zero of
		\[
		M_{\alpha,\alpha^{3/4},\gamma}(r)=
		H_\alpha(r)+2\pi\gamma
		\]
		in $[q_0,q_{2k^2}]$ is simple.
		
		The inequalities
		\eqref{eq:ordinary-positive} and
		\eqref{eq:special-negative-uniform} remain valid for the selected
		$\gamma$.  Therefore, for
		$j=1,\ldots,2k^2$,
		\[
		M(q_{j-1})>0,
		\qquad
		M(r_j)<0,
		\qquad
		M(q_j)>0.
		\]
		By the Intermediate Value Theorem, $M$ has at least one zero in each
		of the intervals
		\[
		(q_{j-1},r_j),
		\qquad
		(r_j,q_j),
		\qquad
		j=1,\ldots,2k^2.
		\]
		These $4k^2$ intervals are pairwise disjoint.  Select one zero from
		each interval and denote them by
		\[
		r_{0,1},\ldots,r_{0,4k^2}.
		\]
		By the choice of $\gamma$, the selected zeros of the first-order radial displacement function are simple
		\[
		M(r_{0,\ell})=0,
		\qquad
		M'(r_{0,\ell})\ne0,
		\qquad
		\ell=1,\ldots,4k^2.
		\]
		Since $r_{0,\ell}>0$,
		\[
		\frac{\mathrm{d}}{\mathrm{d}r}\bigl(rM(r)\bigr)\bigg|_{r=r_{0,\ell}}
		=
		r_{0,\ell}M'(r_{0,\ell})\ne0.
		\]
		Applying the Implicit Function Theorem to $\mathscr E$ in Lemma~\ref{lem:poincare} at $(0,r_{0,\ell})$, we obtain a unique fixed point $r_\ell(\eps)$ of the return map near $r_{0,\ell}$
		for sufficiently small nonzero $\eps$.
		Since the selected zeros are distinct and finite in number, we can choose a common $\eps_0>0$ such that the corresponding fixed points exist and are distinct for every $0<|\eps|<\eps_0$.
		Moreover,
		\[
		\Pi_{\eps,\alpha}'(r_\ell(\eps))-1
		=
		\eps\bigl(r_{0,\ell}M'(r_{0,\ell})+o(1)\bigr),
		\]
		the corresponding fixed points are hyperbolic for every $0<|\eps|<\eps_0$. Hence they determine $4k^2$ hyperbolic limit cycles.
		
		By Lemma~\ref{lem:degree-sing}, the origin is the unique finite singular
		point. Every periodic orbit surrounds a singular point by the
		Poincar\'e Index Theorem, and hence the constructed limit cycles
		surround the origin. Therefore the $4k^2$ hyperbolic
		limit cycles form a single nest around the origin.
		
		This proves Theorem~\ref{thm:main}.
	\end{proof}

	\begin{proof}[Proof of Corollary~\ref{cor:bound}]
		Set
		\[
		k=\left[\frac{n-1}{2}\right].
		\]
		Since $n\ge3$, we have $k\ge1$.
		If $n=2k+1$ is odd, the result follows
		directly from Theorem~\ref{thm:main}.
		Suppose that $n=2k+2$ is even.
		Let $X=(P,Q)$ be a polynomial vector field
		given by Theorem~\ref{thm:main}. Then
		$\deg X=2k+1$, and $X$ has at least $4k^2$
		hyperbolic limit cycles in a single nest
		around its unique finite singular point. For $\delta\in\mathbb R$, consider
		\[
		X_\delta=(P_\delta,Q_\delta)
		=
		\bigl(
		P+\delta x^{2k+2},
		Q+\delta x^{2k+1}y
		\bigr).
		\]
		For $\delta\ne0$, we have
		$\deg X_\delta=2k+2=n$.
		Moreover,
		\[
		\begin{aligned}
			xQ_\delta-yP_\delta
			&=xQ-yP\\
			&=(x^2+y^2)\Omega_\alpha>0
		\end{aligned}
		\]
		for  $(x,y)\ne(0,0)$.
		Since $X_\delta(0,0)=0$, the origin
		remains the unique finite singular point.
		By the persistence of hyperbolic periodic
		orbits, the $4k^2$ hyperbolic limit
		cycles of $X$ persist for sufficiently
		small $|\delta|>0$. These cycles remain
		nested around the origin.
		Thus, for $n\ge3$, there exists
		a polynomial vector field of degree $n$
		with at least
		\[
		4k^2=
		4\left[\frac{n-1}{2}\right]^2
		\]
		hyperbolic limit cycles in a single nest
		around its unique finite singular point.
	\end{proof}

	\section{A polynomial construction and a quintic example}\label{sec:construction}

	In this section, we construct polynomials $F(x,y)$ and $G(x,y)$ satisfying Assumption~\ref{ass:geometry} for every $k\ge1$. We first give a family of such polynomials and then consider the case $k=2$.

	\subsection{A polynomial family satisfying Assumption~\ref{ass:geometry}}


	We now give the explicit choice of these polynomials. Let
	\[
	\mathfrak p_1=2<\mathfrak p_2=3<\mathfrak p_3=5<\cdots
	\]
	be the increasing sequence of primes, and set
	\begin{equation}\label{eq:explicit-k-data}
		\begin{gathered}
			\mathfrak m_k=\mathfrak p_k,
			\qquad
			\mathfrak q_k=\mathfrak p_{k+1},
			\qquad
			\mathfrak n_k=\mathfrak p_{2k},
			\\[2mm]
			A_k=
			\begin{cases}
				1, & k=1,2,\\[2mm]
				\displaystyle
				\max\left\{
				\left[\frac{\mathfrak m_k+3}{4}\right],
				\left[
				\sqrt{\frac{\mathfrak n_k^2+2}{8\mathfrak q_k-7}}
				\right]+1
				\right\},
				& k\ge3,
			\end{cases}
			\\[2mm]
			\kappa_i=A_k\mathfrak p_i,
			\qquad
			L_i(x,y)=y+1+\kappa_i^2-2\kappa_i x,
			\qquad 1\le i\le k.
		\end{gathered}
	\end{equation}
	For $i<j$, define
	\begin{equation*}
		m_{ij}
		=
		\left(
		\frac{\kappa_i+\kappa_j}{2},
		\kappa_i\kappa_j-1
		\right),
		\qquad
		R_{ij}(x,y)
		=
		\prod_{\ell\ne i,j}L_\ell(x,y),
	\end{equation*}
	and
	\begin{equation}\label{eq:explicit-k-F}
		\begin{aligned}
			P_k(x,y)
			&=
			\sum_{1\le i<j\le k}
			(-1)^{j-i-1}
			\frac{R_{ij}(x,y)}{R_{ij}(m_{ij})},
			\\
			F_{k,\mu}(x,y)
			&=
			\prod_{i=1}^kL_i(x,y)+\mu P_k(x,y).
		\end{aligned}
	\end{equation}
	The denominators $R_{ij}(m_{ij})$ in
	\eqref{eq:explicit-k-F} are nonzero by
	\eqref{eq:no-triple-line} in Appendix~\ref{app:geometry-proof}.
	Finally, let
	\begin{equation}\label{eq:explicit-k-G}
		c_j=A_k\mathfrak p_{k+j},
		\qquad
		G_k(x,y)=\prod_{j=1}^k(x-c_j).
	\end{equation}

	\begin{proposition}\label{prop:realization}
		For every integer $k\ge1$, there exists $\mu_k>0$ such that, for each $0<\mu<\mu_k$, the polynomials
		\[
		F=F_{k,\mu},\qquad G=G_k
		\]
		defined in \eqref{eq:explicit-k-F} and \eqref{eq:explicit-k-G} satisfy Assumption~\ref{ass:geometry}.
	\end{proposition}

	The proof of Proposition~\ref{prop:realization} is given in Appendix~\ref{app:geometry-proof}. In particular, the first assertion of Theorem~\ref{thm:main} holds for every $k\ge1$.
\subsection{A quintic example}
	
	For $k=2$, the first four primes give
	\[
	(\mathfrak m_2,\mathfrak q_2,\mathfrak n_2)=(3,5,7),
	\qquad
	A_2=1,
	\]
	and
	\[
	(\kappa_1,\kappa_2)=(2,3),
	\qquad
	(c_1,c_2)=(5,7).
	\]
	Taking
	$\mu=1/4$, we obtain
	\begin{equation*}
		\begin{aligned}
			F(x,y)
			&=(y+5-4x)(y+10-6x)+\frac14\\
			&=24x^2-10xy-70x+y^2+15y+\frac{201}{4},\\
			G(x,y)
			&=(x-5)(x-7)=x^2-12x+35,
		\end{aligned}
	\end{equation*}
	from \eqref{eq:explicit-k-F} and \eqref{eq:explicit-k-G}.
	Although Proposition~\ref{prop:realization} requires $\mu$ to be sufficiently small, for
	the explicit value $\mu=1/4$ we verify
	\ref{G1}--\ref{G4} directly.
	
	A direct calculation yields
	\begin{align*}
		\Th F
		&=-10x^2-46xy+15x+10y^2+70y,
		\\
		\Th^2F
		&=-46x^2+40xy+70x+46y^2-15y.
	\end{align*}
	The equations $F_x=F_y=0$ have the unique solution $(5/2,5)$, at
	which $F=1/4$.  Hence $F=0$ is nonsingular.  Moreover,
	\[
	F(0,0)=\frac{201}{4}\ne0.
	\]
	
	The intersections of $F=0$ and $G=0$ are
\begin{equation}\label{eq:k2-exact-intersections}
\begin{aligned}
X_1=\left(5,\frac{35}{2}-\sqrt6\right),\quad
X_2&=\left(5,\frac{35}{2}+\sqrt6\right),\\
X_3=\left(7,\frac{55}{2}-2\sqrt5\right),\quad
X_4&=\left(7,\frac{55}{2}+2\sqrt5\right).
\end{aligned}
\end{equation}
    We denote these four intersection points by
$X_1,\ldots,X_4$, ordered by increasing
distance from the origin.
	A direct calculation shows that
	$\operatorname{Jac}(F,G)\ne0$ and 	$\Th F\neq0$ 
	at all four intersection points,
	which implies the intersections are transverse and none is a circular tangency. 
	Furthermore, the leading homogeneous parts
	\[
	F_2=(y-4x)(y-6x),
	\qquad
	G_2=x^2
	\]
	have no common projective zero.  By B\'ezout's Theorem, the four points
	in \eqref{eq:k2-exact-intersections} therefore exhaust all complex
	projective intersections of $F=0$ and $G=0$.
	
	We next determine the circular tangencies.  Solving
	\[
	F(x,y)=0,\qquad \Th F(x,y)=0
	\]
	gives exactly four real solutions,
	\[
	\begin{aligned}
		T_1&\approx(1.1984742036,-0.3059762042),\\
		T_2&\approx(1.5984820782,-0.2577459684),\\
		T_3&\approx(1.9923484878, 2.5495493740),\\
		T_4&\approx(3.0087874403, 7.4497848813).
	\end{aligned}
	\]
	The computation also verifies
	\[
	\Th^2F(T_i)\ne0,
	\qquad
	G(T_i)\ne0,
	\qquad
	i=1,2,3,4,
	\]
	confirming that all four points are nondegenerate
	circular tangencies of $F=0$ and lie outside $G=0$.
	
	The radii of the tangencies and transverse
	intersections are approximately
	\[
\begin{aligned}
\text{Tangencies:}\quad&
r_1\approx1.2369162680,\quad
r_2\approx1.6191287591,\\
&
r_3\approx3.2356845501,\quad
r_4\approx8.0344319425,\\
\text{Intersections:}\quad&
r_5\approx15.8593145817,\quad
r_6\approx20.5665296294,\\
&
r_7\approx24.0682887318,\quad
r_8\approx32.7294588639.
\end{aligned}
\]

\begin{figure}[p]
		\centering
		\includegraphics[height=.70\textheight]{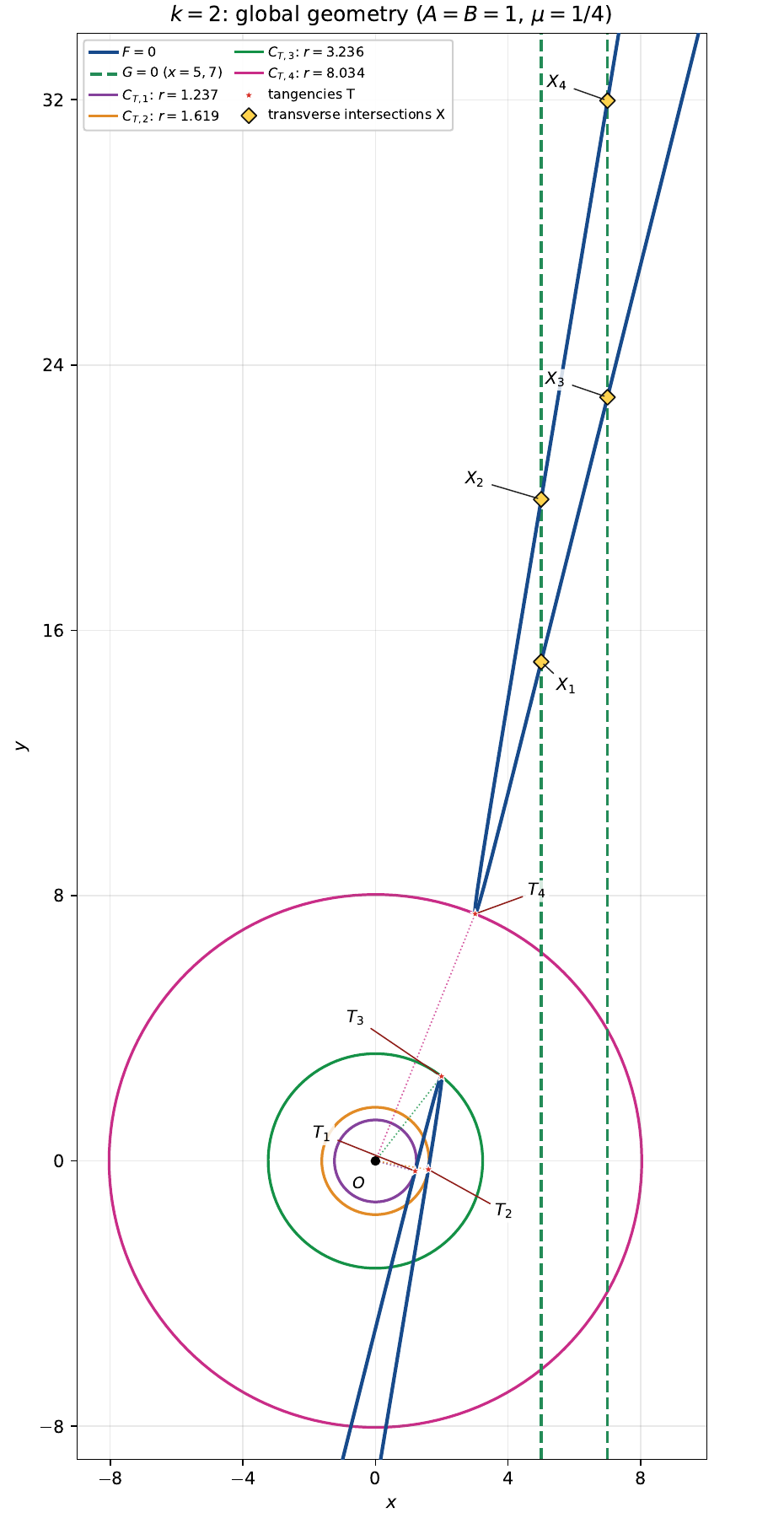}
		\caption{The four  circles are centered at the
			origin and are tangent to $F=0$ at $T_1,\ldots,T_4$. The points
			$X_1,\ldots,X_4$ are the four transverse intersections with the two
			components $x=5,7$ of $G=0$.}
		\label{fig:qgeom}
	\end{figure}

All eight special radii are pairwise distinct.
Figure~\ref{fig:qgeom} shows the four transverse
intersections, the four circular tangencies,
and the corresponding circles centered at
the origin and tangent to $F=0$.
	
	For the numerical computations, we fix
	\begin{equation}\label{eq:k2-numerical-parameters}
		\alpha=10^{-16},
		\qquad
		\lambda=\alpha^{3/4}=10^{-12},
		\qquad
		\beta=100,
		\qquad
		\gamma=100.
	\end{equation}
	Hence, with the parameters in \eqref{eq:k2-numerical-parameters},
	\[
	\Omega_*
	=
	F^2+10^{-16}G^2+10^{-32},
	\]
	and
	\[
	\mathcal R_*
	=
	-F\Th^2F+100F^2+\frac{101}{10^{14}}G^2
	-10^{-10}+10^{-30}.
	\]
	The corresponding  quintic system  is 
	\begin{equation*}
		\begin{aligned}
			\dot x
			&=-y\Omega_*
			+\eps x\mathcal R_*,\\
			\dot y
			&=\phantom{-}x\Omega_*
			+\eps y\mathcal R_*.
		\end{aligned}
	\end{equation*}
	Choose the nine ordinary
	radii
	\begin{equation*}
		(q_0,\ldots,q_8)
		=
		\left(
		1,\frac75,2,5,10,18,22,28,36
		\right).
	\end{equation*}
	We have
	\[
	q_0<r_1<q_1<\cdots<r_8<q_8.
	\]
	
\begin{figure}[ht]
		\centering
		\includegraphics[width=.9\textwidth]{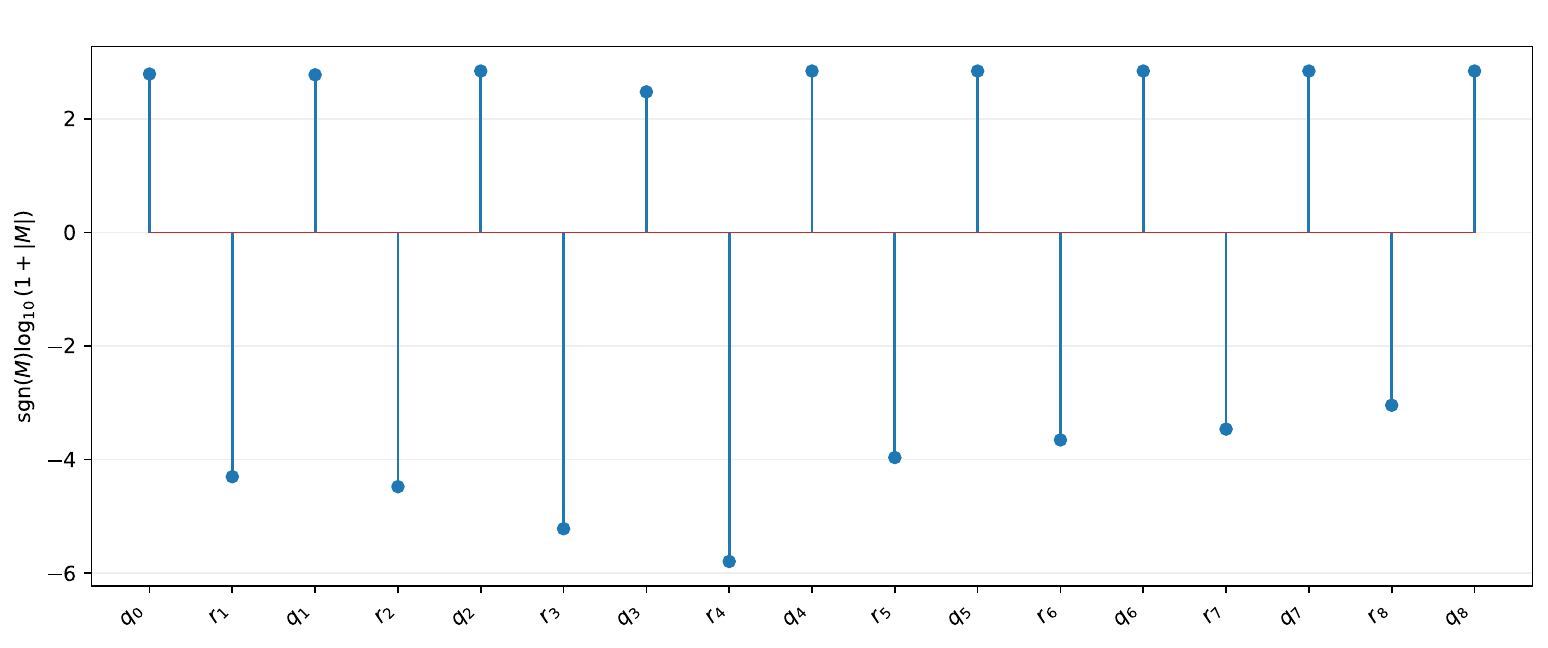}
		\caption{Melnikov function values at the ordinary and special radii.}
		\label{fig:qcert}
	\end{figure}

	Numerical computations give
	\begin{equation*}
		\min_{0\le i\le8}M(q_i)>300,
		\qquad
		\max_{1\le j\le8}M(r_j)<-1000.
	\end{equation*}
	These inequalities show that $M$ alternates
	in sign at the selected radii, as illustrated
	in Figure~\ref{fig:qcert}.
	By continuity, $M$ has at least sixteen
	distinct zeros.
	For sufficiently small  $\eps>0$,
	the displacement function of the Poincar\'e
	return map has the same alternating signs,
	yielding at least sixteen
	limit cycles
	of the quintic system. Numerical approximations of these
	zeros and their corresponding derivatives are given in
	Table~\ref{tab:k2-melnikov-zeros}.

	\begin{table}[htbp]
		\centering
		\small
		\setlength{\tabcolsep}{4pt}
		\caption{Numerical approximations of sixteen zeros
			of the Melnikov function $M$ and their derivatives.
			For $j=1,\ldots,8$, $r_j$ is the $j$th special
			radius, and $r_{j,-}\in(q_{j-1},r_j)$ and
			$r_{j,+}\in(r_j,q_j)$ denote the approximate
			zeros on its left and right, respectively.}
		\label{tab:k2-melnikov-zeros}
		\begin{tabular}{c r r r r}
			\toprule
			$j$ & $r_{j,-}$ & $M'(r_{j,-})$
			& $r_{j,+}$ & $M'(r_{j,+})$ \\
			\midrule
			1 & 1.236850529205 & $-4.644441\times10^{6}$
			& 1.236916470557 & $+4.478307\times10^{9}$ \\
			2 & 1.619054075096 & $-4.367458\times10^{6}$
			& 1.619128950093 & $+5.093029\times10^{9}$ \\
			3 & 3.235663041748 & $-4.553889\times10^{7}$
			& 3.331966820803 & $+3.065730\times10^{3}$ \\
			4 & 7.346755058874 & $-4.908891\times10^{2}$
			& 8.034462049673 & $+3.255135\times10^{7}$ \\
			5 & 15.859314273020 & $-2.107391\times10^{9}$
			& 15.859314890460 & $+2.107391\times10^{9}$ \\
			6 & 20.566529392774 & $-2.716533\times10^{9}$
			& 20.566529866047 & $+2.716534\times10^{9}$ \\
			7 & 24.068288621997 & $-5.751851\times10^{9}$
			& 24.068288841509 & $+5.751852\times10^{9}$ \\
			8 & 32.729458787641 & $-7.392113\times10^{9}$
			& 32.729458940197 & $+7.392114\times10^{9}$ \\
			\bottomrule
		\end{tabular}
	\end{table}

\section{Discussion}\label{sec:discussion}

\noindent\textbf{Main idea.}
The main idea is to use both transverse intersections
and nondegenerate circular tangencies to obtain sign
changes of the first-order Melnikov function.
Near a transverse intersection of $F=0$ and $G=0$,
the term $\lambda(G^2-\beta)$ gives a negative
contribution of order $\lambda\alpha^{-1}$.
Near a circular tangency of $F=0$, the term
$-F\Th^2F$ gives a negative contribution of order
$\alpha^{-1/4}$. The choice $\lambda=\alpha^{3/4}$
balances these contributions. Assumption~\ref{ass:geometry} provides $k^2$ transverse intersections and $k^2$ circular tangencies with pairwise distinct radii. Proposition~\ref{prop:realization} shows that these conditions can be realized for every $k\ge1$.
A suitable constant shift $2\pi\gamma$ makes the
Melnikov function positive at the selected ordinary
radii and negative at the special radii, yielding
at least $4k^2$ zeros. By choosing $\gamma$ outside
a finite exceptional set, these zeros can be made
simple. They give rise to $4k^2$ hyperbolic limit
cycles in a single nest around the unique finite
singular point.

\medskip
\noindent\textbf{Comparison with De Maesschalck and Torregrosa.}
Our construction is closely related to that of
De Maesschalck and Torregrosa
\cite{DeMaesschalckTorregrosa2025}.
Both constructions use perturbations of products
of lines to obtain $k^2$ circular tangencies and
$k^2$ transverse intersections. However, the
polynomials are chosen differently. In Section~\ref{sec:construction}, we give explicit choices of the line parameters and the interpolation polynomial defining $F_{k,\mu}$. The proof of the dynamical conclusion uses only Assumption~\ref{ass:geometry} and is independent of these choices.
Our polynomial $G_k$ is a product of vertical
linear factors, whereas their $G$ is constructed
from a perturbed family of oblique lines.

In \cite{DeMaesschalckTorregrosa2025}, the
transverse intersections are used to obtain
the lower bound for limit cycles, while the
circular tangencies are used to study critical
periods. Our radial perturbation includes the
additional term $-F\Th^2F$, allowing both
configurations to contribute to the number of limit cycles. Both works use a first-order Melnikov
function. De Maesschalck and Torregrosa employ
non-hyperbolic slow-fast analysis, whereas our
proof relies on direct integral estimates in
polar coordinates. Furthermore, our construction
establishes the hyperbolicity of the resulting
limit cycles, which was not proved in
\cite{DeMaesschalckTorregrosa2025}.
This improves their lower bound from
$(n-1)^2/2$ to $(n-1)^2$ for odd degrees $n$.

\medskip
\noindent\textbf{Further questions.}
It remains open whether the lower bound
$(n-1)^2$ is optimal for hyperbolic limit cycles
in a single nest around a unique finite singular
point. It would also be interesting to investigate
whether higher order tangencies or different
radial perturbations can improve this bound.
Another question is whether the same geometric
configurations can yield further lower bounds
for the number of critical periods.

\begin{appendices}
	\crefalias{section}{appendix}
	
	\section{Proof of Proposition~\ref{prop:realization}}
	\label{app:geometry-proof}
	In this appendix, we prove that the family given in Section~\ref{sec:construction} satisfies Assumption~\ref{ass:geometry}. Throughout this appendix, $k\ge1$ is fixed and we write $F_\mu=F_{k,\mu}$.

	\begin{lemma}\label{lem:small-scale-inequalities}
		Let
		\[
		\mathfrak m=\mathfrak p_k,\qquad \mathfrak q=\mathfrak p_{k+1},\qquad
		\mathfrak n=\mathfrak p_{2k},
		\]
		and let $A=A_k$ be defined by \eqref{eq:explicit-k-data}.  If
		$k\ge3$, then
		\begin{equation}\label{eq:small-scale-core}
			A\ge\frac{\mathfrak m}{4},
			\qquad
			A^2(8\mathfrak q-7)>\mathfrak n^2+2,
		\end{equation}
		and
		\begin{equation}\label{eq:small-scale-grid}
			4A^2(\mathfrak q-1)>\mathfrak q(\mathfrak n-\mathfrak q)+1.
		\end{equation}
		For $k\ge1$, one also has
		\begin{equation}\label{eq:small-scale-growth}
			A<\frac{\mathfrak n}{4}+1.
		\end{equation}
	\end{lemma}
	
	\begin{proof}
		For $k\ge3$, the first inequality in \eqref{eq:small-scale-core} follows
		from \eqref{eq:explicit-k-data}.  The inequality $[t]+1>t$ gives the second
		inequality directly from \eqref{eq:explicit-k-data}.
		
		To deduce \eqref{eq:small-scale-grid}, let $d=\mathfrak n-\mathfrak q\ge1$.  Direct expansion
		gives
		\begin{align*}
			&4(\mathfrak q-1)(\mathfrak n^2+2)-(8\mathfrak q-7)\{\mathfrak q(\mathfrak n-\mathfrak q)+1\}\\
			&\qquad
			=4\mathfrak q^3-4\mathfrak q^2-1+(4\mathfrak q-4)d^2-\mathfrak q d.
		\end{align*}
		Here $\mathfrak q\ge7$, so
		\[
		4\mathfrak q^3-4\mathfrak q^2-1
		=4\mathfrak q^2(\mathfrak q-1)-1>0.
		\]
		Moreover,
		\[
		(4\mathfrak q-4)d^2-\mathfrak q d
		=d\{(4\mathfrak q-4)d-\mathfrak q\}
		\ge d(3\mathfrak q-4)>0.
		\]
		Thus
		\[
		\frac{4(\mathfrak q-1)(\mathfrak n^2+2)}{8\mathfrak q-7}>\mathfrak q(\mathfrak n-\mathfrak q)+1.
		\]
		Combining this inequality with
		$A^2>(\mathfrak n^2+2)/(8\mathfrak q-7)$ proves \eqref{eq:small-scale-grid}.
		
		We next prove \eqref{eq:small-scale-growth}.  For $k\ge3$, one has
		$\mathfrak m<\mathfrak n$ and $\mathfrak q\ge7$, so
		\[
		\left[\frac{\mathfrak m+3}{4}\right]<\frac{\mathfrak n}{4}+1,
		\qquad
		\sqrt{\frac{\mathfrak n^2+2}{8\mathfrak q-7}}<\frac{\mathfrak n}{4}.
		\]
		The second inequality follows after squaring from
		$16(\mathfrak n^2+2)<\mathfrak n^2(8\mathfrak q-7)$.  Indeed, the difference between the right and
		left sides is
		\[
		\mathfrak n^2(8\mathfrak q-23)-32\ge169\cdot33-32>0
		\]
		for $\mathfrak q\ge7$ and $\mathfrak n\ge13$.
		Consequently
		\[
		\Biggl[
		\sqrt{\frac{\mathfrak n^2+2}{8\mathfrak q-7}}
		\Biggr]+1
		<\frac{\mathfrak n}{4}+1.
		\]
		This proves \eqref{eq:small-scale-growth}
		for $k\ge3$.
		For $k=1,2$, we have $A=1$ and
		$\mathfrak n=3,7$, respectively.
		The inequality also holds in these cases.
	\end{proof}
	
	\begin{lemma}
		\label{lem:line-arrangement}
		Let $\mathfrak m,\mathfrak q,\mathfrak n,A$ be as in
		Lemma~\ref{lem:small-scale-inequalities}, and
		\[
		\kappa_i=A\mathfrak p_i,
		\qquad
		L_i(x,y)=y+1+\kappa_i^2-2\kappa_i x,
		\qquad 1\le i\le k.
		\]
		For each $1\leq i\leq k$, let $p_i$ be the point on the line $L_i=0$ having
		minimal distance from the origin.  For $i<j$, let $m_{ij}$ be the point of intersection of $L_i=0$ and $L_j=0$.
		Then all the values
		\[
		\rho(p_i),
		\qquad
		\rho(m_{ij}),
		\]
		are pairwise distinct, where $\rho(x,y)=x^2+y^2$.
		
		Moreover, at every intersection point $m_{ij}$, both lines
		$L_i=0$ and $L_j=0$ meet the circle
		\[
		x^2+y^2=\rho(m_{ij})
		\]
		transversely.
	\end{lemma}
	
	\begin{proof}
		A direct calculation gives
		\begin{equation}\label{pimij}
			p_i=\left(
			\frac{2\kappa_i(1+\kappa_i^2)}{1+4\kappa_i^2},
			-\frac{1+\kappa_i^2}{1+4\kappa_i^2}
			\right),
			\qquad
			m_{ij}=\left(\frac{\kappa_i+\kappa_j}{2},\,\kappa_i\kappa_j-1\right).
		\end{equation}
		Let
		\[
		\phi(u)=\frac{(1+u^2)^2}{1+4u^2}.
		\]
		Then
		\[
		\rho(p_i)=\phi(\kappa_i),
		\qquad
		\phi'(u)=
		\frac{4u(2u^2-1)(1+u^2)}
		{(1+4u^2)^2}>0
		\quad\text{for }u\ge1.
		\]
		Since the $\kappa_i\geq1$ are distinct, the values $\rho(p_i)$ are pairwise distinct.
		
		We next consider the squared radii of the intersection points
		$m_{ij}$.  Assume first that $k\ge3$.  Substituting
		$\kappa_i=A\mathfrak p_i$ into  $\rho(m_{ij})$ gives
		\begin{equation}\label{eq:prime-pair-radius}
			\rho(m_{ij})
			=
			A^4(\mathfrak p_i\mathfrak p_j)^2
			+\frac{A^2}{4}
			\bigl(
			\mathfrak p_i^2
			-6\mathfrak p_i\mathfrak p_j
			+\mathfrak p_j^2
			\bigr)
			+1.
		\end{equation}
		By uniqueness of prime factorization, the products
		$\mathfrak p_i\mathfrak p_j$, $i<j$, are pairwise distinct.  We shall
		also use the following elementary estimate.  If
		\[
		T=\mathfrak p_i\mathfrak p_j,
		\qquad
		T'=\mathfrak p_r\mathfrak p_s
		\]
		correspond to two distinct unordered pairs and $T<T'$, then
		\begin{equation}\label{eq:prime-pair-gap}
			(T')^2-T^2\ge29.
		\end{equation}
		Indeed, the smallest product of two distinct primes is $6$.  If
		$T'-T\ge2$, then $T+T'\ge16$, and hence
		\[
		(T')^2-T^2
		=(T'-T)(T'+T)
		\ge32.
		\]
		If $T'-T=1$, one of the two consecutive integers is odd.  An odd
		product of two distinct primes is at least $15$, so
		\[
		T+T'\ge29,
		\]
		which proves \eqref{eq:prime-pair-gap}.
		
		We now estimate the second term in
		\eqref{eq:prime-pair-radius}.  For
		$2\le\mathfrak p_i<\mathfrak p_j\le\mathfrak m$,
		\[
		\mathfrak p_i^2
		-6\mathfrak p_i\mathfrak p_j
		+\mathfrak p_j^2
		=
		(\mathfrak p_i-\mathfrak p_j)^2
		-4\mathfrak p_i\mathfrak p_j.
		\]
		Since
		\[
		(\mathfrak p_i-\mathfrak p_j)^2<\mathfrak m^2,
		\qquad
		\mathfrak p_i\mathfrak p_j<\mathfrak m^2,
		\]
		we obtain
		\[
		-4\mathfrak m^2
		<
		\mathfrak p_i^2
		-6\mathfrak p_i\mathfrak p_j
		+\mathfrak p_j^2
		<
		\mathfrak m^2.
		\]
		Therefore the difference between the corresponding terms for any two
		distinct pairs has absolute value smaller than $5\mathfrak m^2$.
		Using \eqref{eq:prime-pair-radius}, 
		\eqref{eq:prime-pair-gap} and 	$A\ge\frac{\mathfrak m}{4}$ in \eqref{eq:small-scale-core}, we obtain
		\[
		\begin{aligned}
			|\rho(m_{ij})-\rho(m_{rs})|
			&\ge
			A^4
			\left|
			(\mathfrak p_i\mathfrak p_j)^2
			-
			(\mathfrak p_r\mathfrak p_s)^2
			\right|
			-\frac{A^2}{4}
			\left|
			\mathfrak p_i^2
			-6\mathfrak p_i\mathfrak p_j
			+\mathfrak p_j^2
			-\mathfrak p_r^2
			+6\mathfrak p_r\mathfrak p_s
			-\mathfrak p_s^2
			\right| \\
			&>A^2
			\left(29A^2-\frac54\mathfrak m^2
			\right)\ge
			\frac9{16}A^2\mathfrak m^2>0.
		\end{aligned}
		\]
		Hence $\rho(m_{ij})$ are pairwise distinct.
		
		We now compare the squared radii of the  points $p_i$ and
		$m_{ij}$.
		The following elementary inequalities
		will be useful.  For $u\ge2$,
		\[
		5(1+u^2)^2-u^2(1+4u^2)=u^4+9u^2+5>0,
		\]
		and
		\[
		u^2(1+4u^2)-2(1+u^2)^2
		=(2u^2+1)(u^2-2)>0.
		\]
		These inequalities give
		\begin{equation}\label{eq:p-radius-effective-bounds}
			\frac15u^2
			<\frac{(1+u^2)^2}{1+4u^2}
			<\frac12u^2.
		\end{equation}
		For \(a,b\ge3\), we also have
		\[
		a+b=ab\left(\frac1a+\frac1b\right)\le \frac23ab,
		\qquad
		ab-1\ge\frac89ab.
		\]
		Consequently
		\[
		(ab-1)^2\ge\frac{64}{81}a^2b^2>\frac49a^2b^2
		\]
		and
		\[
		\left(\frac{a+b}{2}\right)^2+(ab-1)^2
		<\frac19a^2b^2+a^2b^2=\frac{10}{9}a^2b^2.
		\]
		Thus
		\begin{equation}\label{eq:m-radius-effective-bounds}
			\frac49a^2b^2
			<\left(\frac{a+b}{2}\right)^2+(ab-1)^2
			<\frac{10}{9}a^2b^2.
		\end{equation}
		Since $k\ge3$, one has $A\ge2$ and hence
		$\kappa_i=A\mathfrak p_i\ge4$.  By
		\eqref{eq:p-radius-effective-bounds},
		\[
		\rho(p_i)=\frac{(1+\kappa_i^2)^2}{1+4\kappa_i^2}
		<
		\frac12\kappa_i^2
		\le
		\frac12A^2\mathfrak m^2.
		\]
		On the other hand, \eqref{eq:m-radius-effective-bounds} and
		$\mathfrak p_i\mathfrak p_j\ge6$ give
		\[
		\rho(m_{ij})
		>
		\frac49A^4
		\mathfrak p_i^2\mathfrak p_j^2
		\ge
		16A^4
		\ge
		A^2\mathfrak m^2
		>
		\frac12A^2\mathfrak m^2,
		\]
		where the inequality $16A^2\ge\mathfrak m^2$ follows from
		$A\ge\mathfrak m/4$.  Thus no squared radius $\rho(p_i)$ can coincide
		with any $\rho(m_{rs})$.
		
		For $k=1,2$, the conclusion follows by direct computation.  When
		$k=1$,
		$
		\rho(p_1)=\frac{25}{17}.
		$
		When $k=2$,
		\[
		\rho(p_1)=\frac{25}{17},
		\qquad
		\rho(p_2)=\frac{100}{37},
		\qquad
		\rho(m_{12})=\frac{125}{4},
		\]
		and these three numbers are strictly increasing.  Hence all the
		squared radii
		are pairwise distinct for $k\ge1$.
		
		It remains to prove the transversality assertion.
		Direction vectors for $L_i=0$ and $L_j=0$ are
		\[
		d_i=(1,2\kappa_i),
		\qquad
		d_j=(1,2\kappa_j),
		\]
		respectively.  A line through $m_{ij}$ is tangent to the centered
		circle through $m_{ij}$ precisely when its direction vector is
		orthogonal to $m_{ij}$.  Direct calculation gives
		\[
		m_{ij}\cdot d_i
		=
		\frac{\kappa_j(1+4\kappa_i^2)-3\kappa_i}{2}\quad \text{ and }\quad
		m_{ij}\cdot d_j
		=
		\frac{\kappa_i(1+4\kappa_j^2)-3\kappa_j}{2}.
		\]
		Since $\kappa_j>\kappa_i>1$,
		\[
		\kappa_j(1+4\kappa_i^2)-3\kappa_i
		>
		\kappa_i(1+4\kappa_i^2)-3\kappa_i
		=
		2\kappa_i(2\kappa_i^2-1)>0.
		\]
		Moreover,
		\[
		\kappa_i(1+4\kappa_j^2)-3\kappa_j
		>
		1+4\kappa_j^2-3\kappa_j>0.
		\]
		Thus
		\[
		m_{ij}\cdot d_i>0,
		\qquad
		m_{ij}\cdot d_j>0.
		\]
		Therefore both $L_i=0$ and $L_j=0$ meet the centered circle through
		$m_{ij}$ transversely.
	\end{proof}

	Let $F_0=\prod_{i=1}^k L_i$. For $i<j$ and
	$\ell\notin\{i,j\}$, we have
	\begin{equation}\label{eq:no-triple-line}
		L_\ell(m_{ij})
		=(\kappa_\ell-\kappa_i)
		(\kappa_\ell-\kappa_j)\ne0.
	\end{equation}
	Thus no three of the lines have a common point.
	Moreover,
	\[
	\operatorname{sgn}R_{ij}(m_{ij})
	=(-1)^{j-i-1}.
	\]
	By the definition of $P_k$,
	\begin{equation*}
		P_k(m_{ij})=(-1)^{j-i-1},
		\qquad
		\frac{P_k(m_{ij})}{R_{ij}(m_{ij})}
		=\frac1{|R_{ij}(m_{ij})|}>0.
	\end{equation*}
	
	Fix $i<j$ and introduce the local coordinates
	\[
	X=L_i(x,y),\qquad Y=L_j(x,y).
	\]
	Their Jacobian determinant is
	\[
	\mathfrak d_{ij}
	:=\det\frac{\partial(X,Y)}{\partial(x,y)}
	=2(\kappa_j-\kappa_i)>0.
	\]
	Choose pairwise disjoint neighborhoods $V_{ij}$
	of the points $m_{ij}$ with compact closures
	such that $R_{ij}$ does not vanish on
	$\overline V_{ij}$.
	
	On $V_{ij}$, we have
	\[
	F_\mu
	=R_{ij}(XY+\mu\chi_{ij}(X,Y)),
	\qquad
	\chi_{ij}:=\frac{P_k}{R_{ij}},
	\]
	where $\chi_{ij}$ is real analytic and
	\[
	\chi_{ij}^0:=\chi_{ij}(0,0)
	=\frac1{|R_{ij}(m_{ij})|}>0.
	\]

	Let $\bar\rho(X,Y)$ denote $\rho(x,y)=x^2+y^2$
	in the new coordinates. Then
	\begin{equation}\label{eq:rho-local}
		\bar\rho(X,Y)
		=\rho(m_{ij})+a_{ij}X+b_{ij}Y
		+\mathscr Q_{ij,2}(X,Y),
	\end{equation}
	where $\mathscr Q_{ij,2}$ is a homogeneous
	polynomial of degree two.

	By the chain rule,
	\begin{equation}\label{eq:rho-gradient-identity}
		\nabla\rho(m_{ij})
		=a_{ij}\nabla L_i+b_{ij}\nabla L_j.
	\end{equation}
	Recall that $d_i=(1,2\kappa_i)$ and
	$d_j=(1,2\kappa_j)$ are direction vectors
	of $L_i=0$ and $L_j=0$, respectively.
	They satisfy
	\[
	\begin{aligned}
		\nabla L_i\cdot d_i&=0,
		&\nabla L_j\cdot d_j&=0,\\
		\nabla L_i\cdot d_j
		&=2(\kappa_j-\kappa_i),
		&\nabla L_j\cdot d_i
		&=-2(\kappa_j-\kappa_i).
	\end{aligned}
	\]
	Taking the inner products of both sides of
	\eqref{eq:rho-gradient-identity} with $d_j$
	and $d_i$ gives
	\[
	a_{ij}
	=\frac{\nabla\rho(m_{ij})\cdot d_j}
	{2(\kappa_j-\kappa_i)}>0,
	\qquad
	b_{ij}
	=-\frac{\nabla\rho(m_{ij})\cdot d_i}
	{2(\kappa_j-\kappa_i)}<0.
	\]
	Together with $\chi_{ij}^0>0$, this yields $a_{ij}b_{ij}\chi_{ij}^0<0$.
	This sign condition will be used in the next lemma to prove that, for
	sufficiently small $\mu>0$, exactly two nondegenerate circular
	tangencies of $F_\mu=0$ occur near $m_{ij}$.
	\begin{lemma}\label{lem:two-tangencies}
		For sufficiently small $\mu>0$, the curve $F_\mu=0$ has exactly
		two nondegenerate circular tangencies near each $m_{ij}$.  Denoting
		them by $\tau_{ij}^{\pm}(\mu)$, their squared radii satisfy
		\[
		\rho(\tau_{ij}^{\pm}(\mu))
		=
		\rho(m_{ij})
		\pm C_{ij}\sqrt\mu
		+O(\mu),
		\qquad
		C_{ij}>0.
		\]
	\end{lemma}
	
	\begin{proof}
		Fix $i<j$ and write
		\[
		a=a_{ij},
		\qquad
		b=b_{ij}.
		\]
		Recall that, in the local coordinates $(X,Y)$ introduced above,
		$m_{ij}$ corresponds to $(0,0)$ and
		\begin{equation*}
			\Psi_{ij,\mu}(X,Y)
			=XY+\mu\chi_{ij}(X,Y).
		\end{equation*}
		Moreover, $\bar\rho(X,Y)$ has the form \eqref{eq:rho-local}
		with
		\[
		a=a_{ij}>0,
		\qquad
		b=b_{ij}<0.
		\]
		
		Since $m_{ij}\ne0$, we may choose
		$V_{ij}$ sufficiently small so that
		$\nabla\rho\ne0$ on $V_{ij}$.
		In the local coordinates, circular tangencies
		of $F_\mu=0$ correspond to points where
		the gradients of $\Psi_{ij,\mu}$ and
		$\bar\rho$ are linearly dependent.
		Define
		\[
		\Xi_{ij,\mu}(X,Y)
		=(\Psi_{ij,\mu})_X\bar\rho_Y
		-(\Psi_{ij,\mu})_Y\bar\rho_X.
		\]
		Thus every circular tangency in $V_{ij}$ is a common zero of
		\[
		\Psi_{ij,\mu}=0,
		\qquad
		\Xi_{ij,\mu}=0.
		\]
		
		Using
		\[
		(\Psi_{ij,\mu})_X
		=
		Y+\mu(\chi_{ij})_X,
		\qquad
		(\Psi_{ij,\mu})_Y
		=
		X+\mu(\chi_{ij})_Y
		\]
		and
		\[
		\bar\rho_X=a+O(|X|+|Y|),
		\qquad
		\bar\rho_Y=b+O(|X|+|Y|),
		\]
		we obtain
		\[
		\Xi_{ij,\mu}(X,Y)
		=
		bY-aX+O(X^2+Y^2+\mu).
		\]
		In particular,
		\begin{equation*}
			\frac{\partial\Xi_{ij,0}}{\partial Y}(0,0)=b\ne0.
		\end{equation*}
		The Implicit Function Theorem gives a unique real analytic
		function
		\[
		Y=\varphi(X,\mu)
		\]
		defined near $(X,\mu)=(0,0)$ such that
		\[
		\Xi_{ij,\mu}(X,\varphi(X,\mu))=0.
		\]
		The expansion of $\varphi(X,\mu)$ at the origin is
		\begin{equation}\label{eq:phi-expansion}
			\varphi(X,\mu)
			=
			\frac{a}{b}X+O(X^2+\mu).
		\end{equation}
		
		Define
		\[
		H(X,\mu)=\Psi_{ij,\mu}(X,\varphi(X,\mu)).
		\]
		Using \eqref{eq:phi-expansion} and the
		real analyticity of $\chi_{ij}$, we obtain
		\begin{equation}\label{eq:H-expansion}
			H(X,\mu)
			=\frac{a}{b}X^2+\mu\chi_{ij}^0
			+O\bigl(|X|^3+\mu|X|+\mu^2\bigr).
		\end{equation}
		Since $a>0$ and $b<0$, set
		\[
		c=-\frac{a}{b}>0.
		\]
		Then \eqref{eq:H-expansion} can be written as
		\begin{equation}\label{eq:H-expansion-c}
			H(X,\mu)
			=
			-cX^2+\mu\chi_{ij}^0
			+O\bigl(|X|^3+\mu|X|+\mu^2\bigr).
		\end{equation}
		
		We first determine the size of any zero of $H(\,\cdot\,,\mu)$ near the
		origin.  By the remainder estimate in \eqref{eq:H-expansion}, there exists $K>0$ such
		that
		\[
		\left|
		O\bigl(|X|^3+\mu|X|+\mu^2\bigr)
		\right|
		\le
		K\bigl(|X|^3+\mu|X|+\mu^2\bigr).
		\]
		After restricting $X$ to a sufficiently small
		neighborhood of zero, we have
		\[
		K|X|^3\le\frac{c}{4}X^2.
		\]
		Moreover, one has
		\[
		K\mu|X|
		\le
		\frac{c}{4}X^2+\frac{K^2}{c}\mu^2.
		\]
		Hence, for some constant $C_1>0$,
		\begin{equation}\label{eq:H-remainder-bound}
			\left|
			O\bigl(|X|^3+\mu|X|+\mu^2\bigr)
			\right|
			\le
			\frac{c}{2}X^2+C_1\mu^2.
		\end{equation}
		Suppose that $H(X,\mu)=0$.  From
		\eqref{eq:H-expansion-c} and \eqref{eq:H-remainder-bound},
		\[
		cX^2
		\le
		\chi_{ij}^0\mu
		+\frac{c}{2}X^2
		+C_1\mu^2,
		\]
		and therefore
		\[
		\frac{c}{2}X^2
		\le
		\chi_{ij}^0\mu+C_1\mu^2.
		\]
		Similarly,
		\[
		cX^2
		\ge
		\chi_{ij}^0\mu
		-\frac{c}{2}X^2
		-C_1\mu^2,
		\]
		so that
		\[
		\frac{3c}{2}X^2
		\ge
		\chi_{ij}^0\mu-C_1\mu^2.
		\]
		Since $\chi_{ij}^0>0$, it follows that there exist constants
		$c_0,C_0>0$, independent of sufficiently small $\mu>0$, such that
		every zero of $H(\,\cdot\,,\mu)$ near the origin satisfies
		\begin{equation}\label{eq:X-sqrtmu}
			c_0\sqrt\mu
			\le
			|X|
			\le
			C_0\sqrt\mu.
		\end{equation}
		
		We now show that $H(\,\cdot\,,\mu)$ has exactly two zeros near the
		origin for  sufficiently small $\mu>0$. From
		\eqref{eq:H-expansion-c},
		\[
		H(0,\mu)
		=
		\chi_{ij}^0\mu+O(\mu^2)>0.
		\]
		Choose $M>0$ such that
		$
		cM^2>\chi_{ij}^0.
		$
		Then
		\[
		H(\pm M\sqrt\mu,\mu)
		=
		\mu(\chi_{ij}^0-cM^2)+O(\mu^{3/2})<0
		\]
		for sufficiently small $\mu$. Hence there is at least one zero on each
		side of the origin.
		
		Differentiating \eqref{eq:H-expansion-c} with respect to $X$ gives
		\[
		H_X(X,\mu)
		=
		-2cX+O(X^2+\mu).
		\]
		On the region of \eqref{eq:X-sqrtmu},
		the remainder is $O(\mu)=o(\sqrt\mu)$. Thus, for sufficiently small
		$\mu$,
		\[
		H_X(X,\mu)>0\quad\text{for }X<0,
		\qquad
		H_X(X,\mu)<0\quad\text{for }X>0.
		\]
		Together with \eqref{eq:X-sqrtmu}, this shows that there is exactly one
		zero on each side of the origin. Denote them by
		\[
		X_-(\mu)<0<X_+(\mu).
		\]
		Substituting $X=X_\pm(\mu)$ into
		\eqref{eq:H-expansion} and using
		$H(X_\pm(\mu),\mu)=0$ and
		$X_\pm(\mu)=O(\sqrt\mu)$, we obtain
		\[
		X_\pm(\mu)^2
		=-\frac{b\chi_{ij}^0}{a}\mu
		+O(\mu^{3/2}).
		\]
		Using \eqref{eq:phi-expansion},  \eqref{eq:X-sqrtmu} and the signs of $X_\pm(\mu)$, we obtain
		\begin{equation}\label{eq:XY-tangency-expansion}
			X_\pm(\mu)
			=
			\pm
			\sqrt{-\frac{b\chi_{ij}^0}{a}}\sqrt\mu
			+O(\mu) \quad \text{and}\quad Y_\pm(\mu)
			=
			\frac{a}{b}X_\pm(\mu)+O(\mu).
		\end{equation}
		By the Implicit Function Theorem and the definition
		of $H$, the common zeros of $\Psi_{ij,\mu}$ and
		$\Xi_{ij,\mu}$ in $V_{ij}$ correspond exactly to
		the zeros of $H(\,\cdot\,,\mu)$.
		Hence the two points
		\[
		\bigl(X_\pm(\mu),Y_\pm(\mu)\bigr)
		\]
		are exactly the two circular tangencies of
		$F_\mu=0$ in $V_{ij}$.
		
		We now show that these two points are nondegenerate circular tangencies.
		The monotonicity argument above gives
		\begin{equation}\label{eq:HX-nonzero}
			H_X(X_\pm(\mu),\mu)\neq 0
		\end{equation}
		for sufficiently small $\mu>0$.  Moreover, since
		$(\Xi_{ij,\mu})_Y\to b\neq 0$ as
		$(X,Y,\mu)\to(0,0,0)$, we have
		\begin{equation}\label{eq:XiY-nonzero}
			(\Xi_{ij,\mu})_Y(X_\pm(\mu),Y_\pm(\mu))
			\neq 0.
		\end{equation}
		Differentiating
		\[
		\Xi_{ij,\mu}(X,\varphi(X,\mu))=0
		\]
		with respect to $X$ gives
		\[
		\varphi_X
		=
		-\frac{(\Xi_{ij,\mu})_X}{(\Xi_{ij,\mu})_Y}.
		\]
		Together with
		$H(X,\mu)=\Psi_{ij,\mu}(X,\varphi(X,\mu))$,
		this yields
		\[
		\begin{aligned}
			(\Xi_{ij,\mu})_Y H_X
			&=(\Psi_{ij,\mu})_X(\Xi_{ij,\mu})_Y
			-(\Psi_{ij,\mu})_Y(\Xi_{ij,\mu})_X\\
			&=\det D_{X,Y}
			(\Psi_{ij,\mu},\Xi_{ij,\mu}).
		\end{aligned}
		\]
		Evaluating this identity at the two points and using
		\eqref{eq:HX-nonzero} and \eqref{eq:XiY-nonzero},
		we obtain
		\begin{equation}\label{eq:Jacobian-XY-nonzero}
			\det D_{X,Y}(\Psi_{ij,\mu},\Xi_{ij,\mu})
			\neq 0
		\end{equation}
		at both points. Thus, both circular tangencies are
		nondegenerate.
		
		It remains to transfer this nondegeneracy to the original curve
		$F_\mu=0$. Recall that
		\[
		F_\mu=R_{ij}\Psi_{ij,\mu},
		\qquad
		\mathfrak d_{ij}
		=
		\det\frac{\partial(X,Y)}{\partial(x,y)}
		\ne0.
		\]
		Let
		\[
		\mathscr T_\mu
		=
		y(F_\mu)_x-x(F_\mu)_y.
		\]
		Using $F_\mu=R_{ij}\Psi_{ij,\mu}$, we obtain
		\[
		\begin{aligned}
			2\mathscr T_\mu
			={}&(F_\mu)_x\rho_y-(F_\mu)_y\rho_x\\
			={}&R_{ij}\bigl[
			(\Psi_{ij,\mu})_x\rho_y
			-(\Psi_{ij,\mu})_y\rho_x
			\bigr]
			+U_{ij}\Psi_{ij,\mu},
		\end{aligned}
		\]
		where
		\[
		U_{ij}
		=(R_{ij})_x\rho_y-(R_{ij})_y\rho_x.
		\]
		Since
		\[
		(\Psi_{ij,\mu})_x\rho_y
		-(\Psi_{ij,\mu})_y\rho_x
		=\mathfrak d_{ij}\Xi_{ij,\mu}
		\]
		by the chain rule, it follows that
		\[
		2\mathscr T_\mu
		=R_{ij}\mathfrak d_{ij}\Xi_{ij,\mu}
		+U_{ij}\Psi_{ij,\mu}.
		\]
		At a common zero of $\Psi_{ij,\mu}$ and $\Xi_{ij,\mu}$, differentiation
		gives
		\[
		D_{x,y}(F_\mu,2\mathscr T_\mu)
		=
		\begin{pmatrix}
			R_{ij} & 0\\
			U_{ij} & R_{ij}\mathfrak d_{ij}
		\end{pmatrix}
		D_{X,Y}(\Psi_{ij,\mu},\Xi_{ij,\mu})
		D_{x,y}(X,Y).
		\]
		Taking determinants yields
		\[
		\det D_{x,y}(F_\mu,\mathscr T_\mu)
		=
		\frac{R_{ij}^2\mathfrak d_{ij}^2}{2}
		\det D_{X,Y}(\Psi_{ij,\mu},\Xi_{ij,\mu}).
		\]
		Since $R_{ij}\neq 0$ and $\mathfrak d_{ij}\neq 0$
		at both points, it follows from
		\eqref{eq:Jacobian-XY-nonzero} that
		\[
		\det D_{x,y}(F_\mu,\mathscr T_\mu)\neq 0
		\]
		at both points. Thus the two circular tangencies
		of $F_\mu=0$ in $V_{ij}$ are nondegenerate.
		
		Finally, let $\tau_{ij}^{\pm}(\mu)$
		denote the points corresponding to
		$(X_\pm(\mu),Y_\pm(\mu))$
		in the original $(x,y)$-coordinates. From \eqref{eq:rho-local} and
		\eqref{eq:XY-tangency-expansion},
		\[
		\begin{aligned}
			\rho(\tau_{ij}^{\pm}(\mu))-\rho(m_{ij})
			&=
			aX_\pm(\mu)+bY_\pm(\mu)+O(\mu)\\
			&=
			2aX_\pm(\mu)+O(\mu)\\
			&=
			\pm
			2a
			\sqrt{-\frac{b\chi_{ij}^0}{a}}\sqrt\mu
			+O(\mu).
		\end{aligned}
		\]
		Thus
		\[
		\rho(\tau_{ij}^{\pm}(\mu))
		=
		\rho(m_{ij})
		\pm C_{ij}\sqrt\mu
		+O(\mu),
		\]
		where
		\[
		C_{ij}
		=2a
		\sqrt{-\frac{b\chi_{ij}^0}{a}}
		>0.
		\]
		This proves the lemma.
	\end{proof}
	
	It remains to study the circular tangencies near $p_i$,
	$1\le i\le k$. Recall that $p_i$ is the point on $L_i=0$
	having minimal distance from the origin. We have
	\[
	\Th L_i=x+2\kappa_i y,
	\qquad
	\Th^2L_i=2\kappa_i x-y.
	\]
	From the expression of $p_i$ in \eqref{pimij},
	\[
	\Th L_i(p_i)=0,
	\qquad
	\Th^2L_i(p_i)=1+\kappa_i^2\ne0.
	\]
	By Lemma~\ref{lem:line-arrangement}, no other line
	$L_j=0$ passes through $p_i$ for $i\neq j$. Thus,  writing
	\[
	F_0=L_iR_i,\qquad R_i=\prod_{j\ne i}L_j,
	\]
	we have $R_i(p_i)\ne0$.
	The product rule gives
	\begin{equation*}
		\nabla F_0(p_i)
		=R_i(p_i)\nabla L_i,\qquad
		\nabla(\Th F_0)(p_i)
		=R_i(p_i)\nabla(\Th L_i)
		+(\Th R_i)(p_i)\nabla L_i.
	\end{equation*}
	Since
	\[
	\nabla L_i=(-2\kappa_i,1),
	\qquad
	\nabla(\Th L_i)=(1,2\kappa_i),
	\]
	we obtain
	\[
	\begin{aligned}
		\det D_{x,y}(F_0,-\Th F_0)(p_i)
		&=-R_i(p_i)^2
		\det D_{x,y}(L_i,\Th L_i)\\
		&=R_i(p_i)^2(1+4\kappa_i^2)>0.
	\end{aligned}
	\]
	Hence $p_i$ is a simple common zero of $F_0$
	and $-\Th F_0$, and therefore a nondegenerate
	circular tangency of $F_0=0$.
	
	Now define
	\[
	\mathcal H(x,y,\mu)
	=\bigl(F_\mu(x,y),-\Th F_\mu(x,y)\bigr).
	\]
	By the Implicit Function Theorem, there exists
a unique $C^1$ branch $\tau_i(\mu)$ of simple
common zeros near $p_i$ for sufficiently small
$\mu>0$, with $\tau_i(0)=p_i$.
	Since $\tau_i(\mu)$ is $C^1$ and $\tau_i(0)=p_i$,
	we have
	\[
	\|\tau_i(\mu)-p_i\|=O(\mu),\qquad\rho(\tau_i(\mu))=\rho(p_i)+O(\mu).
	\]
	Thus, exactly one nondegenerate circular tangency
	of $F_\mu=0$ persists near each $p_i$.
	
	We next establish the global regularity of $F_{\mu}=0$ and the
	exact circular tangency count.
	
	\begin{lemma}\label{lem:bezout}
		For sufficiently small $\mu>0$, the real affine curve $F_\mu=0$ is nonsingular.  Moreover,
		\[
		\#\calT(F_\mu)=k^2,
		\]
		and every point of $\calT(F_\mu)$ is a nondegenerate circular tangency.
	\end{lemma}
	
	\begin{proof}
		By \eqref{eq:explicit-k-F}, the homogeneous part
		of degree $k$ of $F_\mu$ is
		\[
		F_k(x,y)=\prod_{i=1}^k(y-2\kappa_ix).
		\]
		Its zeros on $\mathbb{CP}^1$ are the distinct
		points
		$
		\zeta_i=[1:2\kappa_i], i=1,\ldots,k.
		$
		The homogeneous part of degree $k$ of
		$T_\mu=-\Theta F_\mu$ is
		\[
		T_\mu^{[k]}
		=(y\partial_x-x\partial_y)F_k(x,y).
		\]
		A direct calculation gives
		\[
		T_\mu^{[k]}(1,2\kappa_i)
		=-(1+4\kappa_i^2)
		\prod_{\ell\ne i}2(\kappa_i-\kappa_\ell)
		\neq0.
		\]
		Consequently, $\deg T_\mu=k$, and $F_k$ and
		$T_\mu^{[k]}$ have no common zero on
		$\mathbb{CP}^1$.
		
		Lemma~\ref{lem:two-tangencies} and the circular tangencies near the points $p_i$ yield
		\[
		k+2\binom{k}{2}=k^2
		\]
		distinct transverse affine common zeros of
		$F_\mu$ and $T_\mu$. Since the leading homogeneous parts of $F_\mu$
and $T_\mu$ have no common projective zero,
B\'ezout's theorem gives exactly $k^2$
complex projective intersections counted
with multiplicity. The $k^2$ distinct
transverse affine intersections constructed
above already account for the total
intersection multiplicity. Hence there
are no additional intersections, and
$\#\mathcal T(F_\mu)=k^2$.
		The transversality of all common zeros also
		guarantees that the affine curve $F_\mu=0$
		is nonsingular. Indeed, any singular point
		of $F_\mu=0$ would satisfy $T_\mu=0$ and
		\[
		\det D_{x,y}(F_\mu,T_\mu)=0,
		\]
		contradicting the fact that all common zeros
		are transverse. Moreover,
		$
		F_0(0,0)=\prod_{i=1}^k(1+\kappa_i^2)>0.
		$
		By continuity, $F_\mu(0,0)\neq0$ for all
		sufficiently small $\mu>0$.
		
		Finally, Lemma~\ref{lem:two-tangencies} and the
		preceding analysis ensure that all
		$k^2$ circular tangencies have pairwise
		distinct squared radii for sufficiently
		small $\mu>0$.
	\end{proof}
	
	
	\begin{lemma}\label{lem:G-construction} Let $\mathfrak m,\mathfrak q,\mathfrak n,A$ be as in Lemma~\ref{lem:small-scale-inequalities}, and let $\kappa_{\max}=A\mathfrak m$. For sufficiently small $\mu>0$, the polynomial \[ G=G_k=\prod_{j=1}^k(x-c_j), \qquad c_j=A\mathfrak p_{k+j}, \] has exactly $k^2$ real transverse intersections with $F_\mu=0$. Their squared radii are pairwise distinct and are distinct from all values of $\rho$ on $\calT(F_\mu)$. \end{lemma}
	\begin{proof}
		When $\mu=0$, the vertical line $x=c_j$ intersects $L_i=0$ at
		\begin{equation*}
			z_{ij}^{0}
			=
			\bigl(c_j,\,2\kappa_i c_j-1-\kappa_i^2\bigr).
		\end{equation*}
		For $1\le i,j,\ell\le k$, we have
		\[
		c_j\ge A\mathfrak q>A\mathfrak m=\kappa_{\max}
		\ge \frac{\kappa_i+\kappa_\ell}{2}.
		\]
		It follows that the line $x=c_j$ does not
		pass through any intersection point $m_{i\ell}$
		of two distinct lines $L_i=0$ and $L_\ell=0$.
		Their squared radii are
		\begin{equation}\label{eq:explicit-G-radii}
			\begin{aligned}
				\rho(z_{ij}^{0})
				&=c_j^2+(2\kappa_i c_j-1-\kappa_i^2)^2\\
				&=
				(1+4\kappa_i^2)c_j^2
				-4\kappa_i(1+\kappa_i^2)c_j
				+(1+\kappa_i^2)^2.
			\end{aligned}
		\end{equation}
		Writing
		\[
		u=\mathfrak p_i,
		\qquad
		q=\mathfrak p_{k+j},
		\]
		so that $\kappa_i=Au$ and $c_j=Aq$, \eqref{eq:explicit-G-radii} becomes
		\begin{equation}\label{eq:prime-grid-radius}
			\rho(z_{ij}^{0})
			=
			A^2q^2+
			\bigl[A^2u(2q-u)-1\bigr]^2.
		\end{equation}
		
		We first prove that these $k^2$ squared radii are pairwise distinct.
		Assume first that $k\ge3$ and suppose that  two pairs
		$
		(u,q)\ne(v,w)
		$
		with
		\[
		u,v\in\{\mathfrak p_1,\ldots,\mathfrak p_k\},
		\qquad
		q,w\in\{\mathfrak p_{k+1},\ldots,\mathfrak p_{2k}\}
		\]
		satisfy
		\begin{equation}\label{Ruq=Rvw}
			\mathscr R(u,q)=\mathscr R(v,w),
		\end{equation}
		where, by \eqref{eq:prime-grid-radius},
		\[
		\mathscr R(u,q)
		=
		A^2q^2+\bigl[A^2u(2q-u)-1\bigr]^2.
		\]
		Set
		\[
		h=u(2q-u),
		\qquad
		\widetilde h=v(2w-v).
		\]
		Thus
		\begin{equation}\label{eq:grid-exact-difference}
			(h-\widetilde h)
			\bigl[A^2(h+\widetilde h)-2\bigr]
			=
			w^2-q^2
		\end{equation}
		from \eqref{Ruq=Rvw}.
		If $h=\widetilde h$, then $q=w$.  The function
		$t\mapsto t(2q-t)$ is strictly increasing
		for $0<t<q$. Together with
		\[
		u,v\le\mathfrak m<\mathfrak q\le q,
		\]
		this gives $u=v$.
		Suppose now that $h\ne\widetilde h$.  Since $h$ and
		$\widetilde h$ are integers,
		\[
		|h-\widetilde h|\ge1.
		\]
		Moreover, one has
		\[
		h=u(2q-u)\ge4(q-1),
		\qquad
		\widetilde h=v(2w-v)\ge4(w-1),
		\]
		because
		\[
		u(2q-u)-4(q-1)
		=
		(u-2)(2q-u-2)\ge0,
		\]
		and similarly for $v$ and $w$.
		Set
		\[
		d=\mathfrak n-\mathfrak q.
		\]
		By \eqref{eq:small-scale-grid},
		\[
		4A^2(\mathfrak q-1)>\mathfrak q d+1,
		\]
		which  implies $4A^2>d$.  Hence
		\[
		\begin{aligned}
			A^2(h+\widetilde h)-2-
			d(q+w)&\ge(4A^2-d)(q+w)-8A^2-2\\
			&\ge2\mathfrak q(4A^2-d)-8A^2-2\\
			&=8A^2(\mathfrak q-1)-2\mathfrak q d-2\\
			&>0.
		\end{aligned}
		\]
		On the other hand,
		\[
		|w^2-q^2|
		=
		|w-q|(w+q)
		\le
		d(w+q).
		\]
		Thus the absolute value of the left-hand side of
		\eqref{eq:grid-exact-difference} is strictly larger than that of the
		right-hand side, a contradiction.  Therefore all values in
		\eqref{eq:explicit-G-radii} are pairwise distinct.
		
		By
		\eqref{eq:p-radius-effective-bounds},
		\[
		\rho(p_i)
		<
		\frac12A^2\mathfrak m^2
		<
		A^2\mathfrak q^2
		\le
		\rho(z_{ij}^{0}),
		\]
		so
		\[
		\rho(z_{ij}^{0})\ne\rho(p_\ell)
		\]
		for $i,j,\ell$.
		
		It remains to show that
		$\rho(z_{ij}^0)\ne\rho(m_{r\ell})$
		for all $1\le i,j\le k$ and
		$1\le r<\ell\le k$.
		Retaining the notation $u,q,h$ introduced above,
		set
		\[
		s=\mathfrak p_r\mathfrak p_\ell,
		\qquad
		t=\frac{\mathfrak p_r+\mathfrak p_\ell}{2}.
		\]
		By \eqref{pimij}, we have
		\[
		\rho(m_{r\ell})
		=A^2t^2+(A^2s-1)^2.
		\]
		
		Suppose that
		\[
		\rho(z_{ij}^0)=\rho(m_{r\ell})
		\]
		for some $i,j,r,\ell$. Together with
		\eqref{eq:prime-grid-radius}, this gives
		\[
		A^2q^2+(A^2h-1)^2
		=A^2t^2+(A^2s-1)^2.
		\]
		Moreover, we obtain
		\begin{equation}\label{eq:grid-node-exact-difference}
			(h-s)\bigl[A^2(h+s)-2\bigr]
			=t^2-q^2.
		\end{equation}
		
		The inequalities
		\[
		t\le\mathfrak m<\mathfrak q\le q
		\]
		show that the right-hand side of
		\eqref{eq:grid-node-exact-difference} is negative.
		The estimate $h\ge4(q-1)$ established above
		also gives $A^2(h+s)-2>0$.
		It follows that $h<s$.
		
		As $h$ and $s$ are integers, we have
		\[
		s-h\ge1,
		\qquad
		h+s\ge2h+1\ge8\mathfrak q-7.
		\]
		Applying \eqref{eq:small-scale-core} to
		\eqref{eq:grid-node-exact-difference}, we obtain
		\[
		\begin{aligned}
			q^2-t^2
			&=(s-h)\bigl[A^2(h+s)-2\bigr]\\
			&\ge A^2(8\mathfrak q-7)-2\\
			&>\mathfrak n^2.
		\end{aligned}
		\]
		This contradicts
		\[
		q^2-t^2<q^2\le\mathfrak n^2.
		\]
		Therefore,
		\[
		\rho(z_{ij}^0)\ne\rho(m_{r\ell})
		\]
		for $1\le i,j\le k$ and
		$1\le r<\ell\le k$.
		
		For $k=1$ and $k=2$, the same conclusions follow directly from the
		explicit values.  For $k=1$,
		\[
		\rho(p_1)=\frac{25}{17},
		\qquad
		\rho(z_{11}^{0})=58.
		\]
		For $k=2$, the four squared radii are
		\[
		\begin{aligned}
			\rho(z_{11}^0)=250,
			\qquad \rho(z_{12}^0)=578,\qquad
			\rho(z_{21}^0)=425,
			\qquad \rho(z_{22}^0)=1073,
		\end{aligned}
		\]
		which are pairwise distinct and are distinct from the 
		tangency squared radii computed in the proof of
		Lemma~\ref{lem:line-arrangement}.
		
		We next consider the perturbation for $\mu>0$.
		At $z_{ij}^0$, we have $L_i(z_{ij}^0)=0$
		and $L_\ell(z_{ij}^0)\neq0$ for all $\ell\neq i$.
		Differentiating $F_0=L_iR_i$ with respect to $y$
		gives
		\[
		(F_0)_y(z_{ij}^0)
		=\prod_{\ell\neq i}L_\ell(z_{ij}^0)\neq0.
		\]
		
		Moreover,
		\[
		G_x(z_{ij}^{0})
		=
		\prod_{\ell\ne j}(c_j-c_\ell)
		\ne0,
		\qquad
		G_y(z_{ij}^{0})=0.
		\]
		Therefore
		\[
		\det D_{x,y}(F_0,G)(z_{ij}^{0})
		=
		-(F_0)_y(z_{ij}^{0})G_x(z_{ij}^{0})
		\ne0.
		\]
		Thus $z_{ij}^{0}$ are transverse intersections of $F_0=0$ and
		$G=0$.
		
		By the Implicit Function Theorem,
for sufficiently small $\mu>0$,
there exists a unique transverse intersection
$z_{ij}(\mu)$ near each $z_{ij}^0$.
		Consequently,
		$
		\rho(z_{ij}(\mu))
		\longrightarrow
		\rho(z_{ij}^{0})
		$ as $\mu\to0^+$.
		The values $\rho(z_{ij}^0)$ are pairwise distinct
		and differ from all $\rho(p_i)$ and
		$\rho(m_{r\ell})$. As $\mu\to0^+$, the points
		$z_{ij}(\mu)$ converge to $z_{ij}^0$, while the
		circular tangencies of $F_\mu=0$ converge to
		the corresponding points $p_i$ or $m_{r\ell}$.
		These distinctions therefore persist for all
		sufficiently small $\mu>0$. Consequently,
		the squared radii $\rho(z_{ij}(\mu))$ are
		pairwise distinct and differ from those of
		all points in $\mathcal T(F_\mu)$.
		
		It remains to exclude additional intersections.  The leading
		homogeneous parts of $G$ and $F_\mu$ are
		$
		x^k
		$ and
		$
		\prod_{i=1}^k(y-2\kappa_ix)
		$,
		respectively.  On the projective line at infinity, the only
		zero of $x^k$ is $[0:1:0]$, which is not
		a zero of $\prod_{i=1}^k(y-2\kappa_i x)$.
		Thus $F_\mu$ and $G$ have no common point at infinity.  Since both
		polynomials have degree $k$, B\'ezout's theorem gives $k^2$ complex
		projective intersections counted with multiplicity.  The $k^2$
		transverse real affine intersections constructed above already have
		total multiplicity $k^2$.  Therefore there are no further
		intersections.
		This proves the lemma.
	\end{proof}
	
	By \eqref{eq:explicit-k-F} and \eqref{eq:explicit-k-G}, both polynomials have degree $k$. Combining Lemmas~\ref{lem:bezout} and \ref{lem:G-construction}, we obtain \ref{G1}--\ref{G4}. Since only finitely many smallness conditions on $\mu$ have been imposed, there exists $\mu_k>0$ such that all of them hold simultaneously for
	\[
	0<\mu<\mu_k.
	\]
	This proves Proposition~\ref{prop:realization}.

\end{appendices}

\section*{Acknowledgements}
The authors are supported by the National Natural Science Foundation of China (No. 12371182), the Hunan Provincial Natural Science Foundation of China (No. 2024JJ4048), the Science and Technology Innovation Program of Hunan Province (No. 2024RC3002) and the Hunan Basic Science Research Center for Mathematical Analysis (2024JC2002).

\bibliographystyle{abbrv}
\bibliography{references}

@article{ChristopherLloyd1995,
  author  = {C. J. Christopher and N. G. Lloyd},
  title   = {Polynomial systems: a lower bound for the {Hilbert} numbers},
  journal = {Proc. Roy. Soc. London Ser. A},
  volume  = {450},
  year    = {1995},
  pages   = {219--224}
}

@article{DeMaesschalckTorregrosa2025,
  author  = {{De Maesschalck}, P. and J. Torregrosa},
  title   = {Limit cycles and critical periods with non-hyperbolic slow-fast systems},
  journal = {J. Differential Equations},
  volume  = {433},
  year    = {2025},
  pages   = {113307}
}

@article{Gasull2021,
  author  = {A. Gasull},
  title   = {Some open problems in low dimensional dynamical systems},
  journal = {SeMA J.},
  volume  = {78},
  year    = {2021},
  pages   = {233--269}
}

@article{GasullSantana2025,
  author  = {A. Gasull and P. H. R. Santana},
  title   = {A note on {Hilbert} 16th problem},
  journal = {Proc. Amer. Math. Soc.},
  volume  = {153},
  year    = {2025},
  pages   = {669--677}
}

@article{GouveiaTorregrosa2021,
  author  = {L. F. S. Gouveia and J. Torregrosa},
  title   = {Lower bounds for the local cyclicity of centers using high order developments and parallelization},
  journal = {J. Differential Equations},
  volume  = {271},
  year    = {2021},
  pages   = {447--479}
}

@book{Han2017,
  author    = {M. Han},
  title     = {Bifurcation Theory of Limit Cycles},
  publisher = {Science Press and Alpha Science International},
  address   = {Beijing--Oxford},
  year      = {2017}
}

@article{HanLi2012,
  author  = {M. Han and J. Li},
  title   = {Lower bounds for the {Hilbert} number of polynomial systems},
  journal = {J. Differential Equations},
  volume  = {252},
  year    = {2012},
  pages   = {3278--3304}
}

@article{LiChanChung2002,
  author  = {Li, Jibin and Chan, H. S. Y. and Chung, K. W.},
  title   = {Some lower bounds for {$H(n)$} in {Hilbert}'s 16th problem},
  journal = {Qual. Theory Dyn. Syst.},
  volume  = {3},
  pages   = {345--360},
  year    = {2002},
  doi     = {10.1007/BF02969411}
}

@article{LiLiLlibreZhang2001,
  author  = {C. Li and W. Li and J. Llibre and Z. Zhang},
  title   = {Polynomial systems: a lower bound for the weakened 16th {Hilbert} problem},
  journal = {Extracta Math.},
  volume  = {16},
  year    = {2001},
  pages   = {441--447}
}

@article{LiLlibreYangZhang2009,
  author  = {W. Li and J. Llibre and J. Yang and Z. Zhang},
  title   = {Limit cycles bifurcating from the period annulus of quasi-homogeneous centers},
  journal = {J. Dynam. Differential Equations},
  volume  = {21},
  year    = {2009},
  pages   = {133--152}
}

@article{ProhensTorregrosa2019,
  author  = {R. Prohens and J. Torregrosa},
  title   = {New lower bounds for the {Hilbert} numbers using reversible centers},
  journal = {Nonlinearity},
  volume  = {32},
  year    = {2019},
  pages   = {331--355}
}

@book{Roussarie1998,
  author    = {R. Roussarie},
  title     = {Bifurcations of Planar Vector Fields and {Hilbert}'s Sixteenth Problem},
  series    = {Progress in Mathematics},
  volume    = {164},
  publisher = {Birkh{\"a}user},
  address   = {Basel},
  year      = {1998}
}

@article{CimaGasullDaSilva2008,
  author  = {Cima, Anna and Gasull, Armengol and da Silva, Paulo R.},
  title   = {On the number of critical periods for planar polynomial systems},
  journal = {Nonlinear Anal.},
  volume  = {69},
  pages   = {1889--1903},
  year    = {2008},
  doi     = {10.1016/j.na.2007.07.031}
}

@article{GasullLiuYang2010,
  author  = {Gasull, Armengol and Liu, Changjian and Yang, Jiazhong},
  title   = {On the number of critical periods for planar polynomial systems of arbitrary degree},
  journal = {J. Differential Equations},
  volume  = {249},
  pages   = {684--692},
  year    = {2010},
  doi     = {10.1016/j.jde.2010.01.002}
}

@article{Cen2021,
  author  = {Cen, Xiuli},
  title   = {New lower bound for the number of critical periods for planar polynomial systems},
  journal = {J. Differential Equations},
  volume  = {271},
  pages   = {480--498},
  year    = {2021},
  doi     = {10.1016/j.jde.2020.08.036}
}

@article{DeMaesschalckTorregrosa2024,
  author  = {{De Maesschalck}, P. and J. Torregrosa},
  title   = {Critical periods in planar polynomial centers near a maximum number of cusps},
  journal = {J. Differential Equations},
  volume  = {380},
  pages   = {181--197},
  year    = {2024},
  doi     = {10.1016/j.jde.2023.10.034}
}

@book{ChristopherLiTorregrosa2024,
author = {Christopher, Colin J. and Li, Chengzhi and Torregrosa, Joan},
  title     = {Limit Cycles of Differential Equations},
  edition   = {2nd},
  series    = {Advanced Courses in Mathematics -- CRM Barcelona},
  publisher = {Birkh{\"a}user},
  address   = {Cham},
  year      = {2024},
  doi       = {10.1007/978-3-030-59656-9}
}

@article{Otrokov1954,
  author  = {Otrokov, N. F.},
  title   = {On the number of limit cycles of a differential equation in a neighborhood of a singular point},
  journal = {Mat. Sb.},
  volume  = {34(76)},
  pages   = {127--144},
  year    = {1954},
  note    = {In Russian}
}

@article{Movasati2004,
  author  = {Movasati, Hossein},
  title   = {Center conditions: rigidity of logarithmic differential equations},
  journal = {J. Differential Equations},
  volume  = {197},
  pages   = {197--217},
  year    = {2004},
  doi     = {10.1016/j.jde.2003.07.002}
}

@article{LiangTorregrosa2015,
  author  = {Liang, Haihua and Torregrosa, Joan},
  title   = {Parallelization of the {Lyapunov} constants and cyclicity for centers of planar polynomial vector fields},
  journal = {J. Differential Equations},
  volume  = {259},
  pages   = {6494--6509},
  year    = {2015},
  doi     = {10.1016/j.jde.2015.07.027}
}

@article{GineGouveiaTorregrosa2021,
  author  = {Gin{\'e}, Jaume and Gouveia, Luiz F. S. and Torregrosa, Joan},
  title   = {Lower bounds for the local cyclicity for families of centers},
  journal = {J. Differential Equations},
  volume  = {275},
  pages   = {309--331},
  year    = {2021},
  doi     = {10.1016/j.jde.2020.11.035}
}

@article{BastosBuzziTorregrosa2021,
  author  = {Bastos, Jefferson L. R. and
             Buzzi, Claudio A. and
             Torregrosa, Joan},
  title   = {Orbitally symmetric systems
             with applications to planar centers},
  journal = {Commun. Pure Appl. Anal.},
  volume  = {20},
  pages   = {3319--3346},
  year    = {2021},
  doi     = {10.3934/cpaa.2021107}
}

@article{Ilyashenko1969,
  author  = {Ilyashenko, {\relax Yu}. S.},
  title   = {The origin of limit cycles under perturbation
             of the equation {$dw/dz=-R_z/R_w$},
             where {$R(z,w)$} is a polynomial},
  journal = {Math. USSR-Sb.},
  volume  = {7},
  year    = {1969},
  pages   = {353--364}
}

@article{Gavrilov2001Invent,
  author  = {Gavrilov, Lubomir},
  title   = {The infinitesimal 16th {Hilbert} problem
             in the quadratic case},
  journal = {Invent. Math.},
  volume  = {143},
  year    = {2001},
  pages   = {449--497}
}

@article{Kaloshin2003Invent,
  author  = {Kaloshin, Vadim},
  title   = {The existential {Hilbert} 16-th problem
             and an estimate for cyclicity
             of elementary polycycles},
  journal = {Invent. Math.},
  volume  = {151},
  year    = {2003},
  pages   = {451--512}
}

@article{BinyaminiNovikovYakovenko2010,
  author  = {Binyamini, Gal and Novikov, Dmitry
             and Yakovenko, Sergei},
  title   = {On the number of zeros of {Abelian}
             integrals: A constructive solution
             of the infinitesimal {Hilbert}
             sixteenth problem},
  journal = {Invent. Math.},
  volume  = {181},
  year    = {2010},
  pages   = {227--289}
}

@article{ShiWang2027,
  author  = {Shi, Hongwei and Wang, Shaoqing},
  title   = {Square estimate of the number of limit cycles
             near homoclinic loops and heteroclinic
             loops connecting hyperbolic saddles},
  journal = {J. Differential Equations},
  volume  = {489},
  year    = {2027},
  pages   = {114885}
}
\end{document}